\documentclass[11pt,letterpaper]{article}
\usepackage[T1]{fontenc}
\usepackage{amsmath,amsthm,amssymb}
\usepackage[margin=1.05in]{geometry}
\usepackage{microtype}
\usepackage{xcolor}
\usepackage{enumitem}
\usepackage{fancyhdr}
\definecolor{paperlink}{RGB}{0,0,114}
\usepackage{hyperref}
\hypersetup{colorlinks=true,linktoc=all,linkcolor=paperlink,citecolor=paperlink,urlcolor=paperlink,
  pdfstartview=Fit,pdftitle={Global well-posedness for the no-slip Navier-Stokes equations in a half-plane with measure-valued initial vorticity},
  pdfsubject={Two-dimensional incompressible flow, measure data and the initial vorticity layer}}
\setlist[enumerate]{leftmargin=2.3em,itemsep=0.3em,topsep=0.4em}
\numberwithin{equation}{section}
\newtheorem{theorem}{Theorem}[section]
\newtheorem{proposition}[theorem]{Proposition}
\newtheorem{lemma}[theorem]{Lemma}
\newtheorem{corollary}[theorem]{Corollary}
\theoremstyle{definition}
\newtheorem{definition}[theorem]{Definition}
\newtheorem{example}[theorem]{Example}
\newcommand{\R}{\mathbb R}
\newcommand{\M}{\mathcal M}
\newcommand{\D}{\mathcal D}
\newcommand{\K}{\mathcal K}
\newcommand{\A}{\mathcal A}
\newcommand{\X}{\mathcal X}
\newcommand{\Z}{\mathcal Z}
\newcommand{\LL}{\mathcal L}
\newcommand{\PP}{\mathbb P}
\newcommand{\ind}{\mathbf 1}
\newcommand{\ga}{\mathfrak g}
\newcommand{\norm}[1]{\lVert #1\rVert}
\newcommand{\abs}[1]{\lvert #1\rvert}
\newcommand{\dv}{\operatorname{div}}
\newcommand{\curl}{\operatorname{curl}}
\newcommand{\tv}[1]{\norm{#1}_{\M}}
\newcommand{\xt}[1]{\norm{#1}_{X_T}}
\newcommand{\yt}[1]{\norm{#1}_{Y_T}}
\newcommand{\wt}[3]{\norm{#1}_{#2,#3}}
\newcommand{\dd}{\,\mathrm{d}}
\newcommand{\weakstar}{\rightharpoonup^{*}}
\newcommand{\arxiv}[1]{\href{https://arxiv.org/abs/#1}{arXiv:#1}}
\date{}
\author{Zhong Tan\textsuperscript{1}\qquad Yucong Wang\textsuperscript{2,3,*}\qquad Yunshun Wu\textsuperscript{4}}
\hypersetup{pdfauthor={Zhong Tan, Yucong Wang, Yunshun Wu}}
\makeatletter
\renewcommand{\@maketitle}{%
  \begingroup
  \centering
  {\LARGE\@title\par}
  \vspace{.85em}
  {\large\@author\par}
  \vspace{.9em}
  \footnotesize
  \setlength{\parskip}{.22em}
  \textsuperscript{1}School of Mathematical Sciences, Xiamen University, Xiamen, Fujian 361005, China\par
  \textsuperscript{2}School of Mathematics and Computational Science, Xiangtan University, Xiangtan, Hunan 411105, China\par
  \textsuperscript{3}Hunan Research Center of the Basic Discipline, Fundamental Algorithmic Theory\\
  and Novel Computational Methods, Xiangtan University, Xiangtan, Hunan 411105, China\par
  \textsuperscript{4}School of Mathematical Sciences, Guizhou Normal University, Guiyang, Guizhou 550025, China\par
  \vspace{.7em}
  \textit{Z. Tan}\enspace\href{mailto:tan85@xmu.edu.cn}{\texttt{tan85@xmu.edu.cn}}\quad
  \textit{Y. Wang}\enspace\href{mailto:yucongwang666@163.com}{\texttt{yucongwang666@163.com}}\quad
  \textit{Y. Wu}\enspace\href{mailto:wuyunshun1979@163.com}{\texttt{wuyunshun1979@163.com}}\par
  \vspace{.25em}
  \textsuperscript{*}Corresponding author: Yucong Wang\par
  \endgroup
  \bigskip}
\makeatother
\begin{document}

\title{Global well-posedness for the no-slip Navier--Stokes equations\\
in a half-plane with measure-valued initial vorticity}
\maketitle
\thispagestyle{plain}

\begin{abstract}
We prove global existence and uniqueness of a mild solution to the no-slip Navier--Stokes equations in a half-plane for every finite signed measure of initial vorticity in the interior. Point vortices of arbitrary circulations may accumulate at the wall, and the atomless part of the measure may concentrate near any of the vortices. The interior trace determines the solution even when prescribed only along a sequence of times tending to zero. On the closed half-plane, the initial trace contains an additional measure on the wall whose mass cancels the total interior vorticity. We obtain bounds for all positive times in terms of the initial total variation and prove decay of the scaled vorticity norms without moment assumptions. The proof combines inversion of the linearization at each Oseen vortex with an energy estimate for the difference between the velocity and a time translate of its Stokes evolution. The vorticity and velocity depend locally real analytically on the initial vorticity measured in total variation. If the initial vorticity has a finite second moment in the vertical direction, we determine the large-time profiles of the vorticity and the velocity.
\end{abstract}



\vfill
\begingroup
\small
\noindent\textbf{Author contributions.} Zhong Tan and Yunshun Wu conceived the study. With the assistance of OpenAI Codex, Yucong Wang carried out the mathematical analysis and revised the manuscript. All three authors approved the manuscript for submission.

\medskip
\noindent\textbf{Acknowledgments and funding.} The work of Zhong Tan was supported in part by the National Natural Science Foundation of China (No.~12231016).

\smallskip
\noindent The work of Yucong Wang was supported in part by the National Natural Science Foundation of China (No.~12501290), the Science and Technology Innovation Program of Hunan Province \mbox{(No.~2026RC3168)}, the Natural Science Foundation of Hunan Province (No.~2025JJ60068), the Scientific Research Fund of the Hunan Provincial Education Department (No.~25B0150), the 111 Project (No.~D23017), and the Program for Science and Technology Innovative Research Teams in Higher Educational Institutions of Hunan Province, China.

\smallskip
\noindent The work of Yunshun Wu was supported by the National Natural Science Foundation of China (Nos.~12661045 and~12361046), the Natural Science Research Project of Guizhou Provincial Department of Education \mbox{(No.~QJJ~[2023]~011)}, and the Guizhou Provincial Basic Research Program General Project \mbox{(No.~QianKeHeJiChu~MS[2026]456)}.
\par
\endgroup
\clearpage

\section{Introduction}\label{sec:intro}

Consider the incompressible Navier--Stokes system in a half-plane
\begin{equation}\label{eq:NS}
 \begin{cases}
 \partial_t u+(u\cdot\nabla)u=\Delta u-\nabla\pi & \text{in }(0,\infty)\times H\,,\\
 \dv u=0 & \text{in }(0,\infty)\times H\,,\\
 u=0 & \text{on }(0,\infty)\times\partial H\,.
 \end{cases}
\end{equation}
Here~$H=\R\times(0,\infty)$,~$u=(u_1,u_2)$ is the velocity and~$\pi$ is the pressure. The viscosity is normalized to one. The vorticity~$\omega=\partial_1u_2-\partial_2u_1$ satisfies~$\partial_t\omega+u\cdot\nabla\omega=\Delta\omega$ in~$(0,\infty)\times H$.

Let~$\M(H)=C_0(H)^*$ be the space of finite signed Radon measures on~$H$ with the total variation norm~$\tv{\cdot}$. Here~$C_0(H)$ consists of continuous functions vanishing at the wall and at infinity. We identify integrable functions with the corresponding absolutely continuous measures. For~$x,y\in\R^2$, we write~$x^\perp=(-x_2,x_1)$ and~${y^*=(y_1,-y_2)}$. The velocity is given by~$u=K_H\omega$, where the Biot--Savart operator applied to~$\nu\in\M(H)$ is
\begin{equation}\label{eq:velocity}
 K_H\nu(x)=\int_H\big(k(x-y)-k(x-y^*)\big)\dd\nu(y)\,,\quad
 k(x)=\frac{x^\perp}{2\pi|x|^2}\,.
\end{equation}
Given~$\mu\in\M(H)$, we prescribe the initial vorticity by
\begin{equation}\label{eq:trace}
 \lim_{t\downarrow0}\int_H\varphi(x)\omega(t,x)\dd x
       =\int_H\varphi\dd\mu\quad\text{for all }\varphi\in C_0(H)\,.
\end{equation}
A point vortex in~$H$ induces a tangential velocity at the wall. The no-slip condition gives rise to a layer of vorticity which cancels this velocity. As~$t\downarrow0$, the layer contributes to the trace on~$\overline H$, although its contribution to~\eqref{eq:trace} vanishes.

Giga~\cite{Giga} asked whether the Dirichlet problem~\eqref{eq:NS} admits a solution for every finite measure of initial vorticity. In the whole plane, Cottet~\cite{Cottet}, Giga, Miyakawa, and Osada~\cite{GMO}, and Kato~\cite{Kato} proved global existence for arbitrary finite measures. Gallay and Wayne~\cite{GW} proved that a point vortex generates the Lamb--Oseen vortex uniquely. Gallagher, Gallay, and Lions~\cite{GGL} gave two proofs of this uniqueness result. Gallagher and Gallay~\cite{GG} established uniqueness for general finite measures by separating the large atoms from the rest of the measure. They also proved continuous dependence on the initial vorticity. Bedrossian and Masmoudi~\cite{BM} proved local Lipschitz continuity in total variation, with estimates in~$L^1$ and in the scaled~$L^{4/3}$ norm.

In the half-plane, Maekawa~\cite{Maekawa} derived a solution formula for the vorticity equation with the boundary condition induced by no slip. Abe~\cite{Abe} identified the initial wall measure and proved global existence when the atomic part of the initial vorticity was sufficiently small in total variation. The atomless part was arbitrary. Abe also proved decay of the scaled vorticity norms for the Stokes evolution and asked whether the corresponding decay held for the nonlinear equation.

Dalibard and Gallay~\cite{DG} constructed a global solution for a single point vortex of arbitrary circulation. They proved uniqueness under a short-time bound of order~$t^{-\beta}$, for some~$\beta<1/4$, on the~$L^{4/3}$ distance from the Lamb--Oseen vortex. They also discussed the extension to finitely many vortices and the difficulty of adding an atomless measure. Wang, Yue, and Zhang~\cite{WYZ} obtained a global solution for one point vortex by a different method. They formulated uniqueness in terms of the profiles near the vortex and the wall and outlined a construction for measures supported a positive distance from the wall.

We consider mixtures of point vortices of arbitrary circulations and an arbitrary atomless measure. The latter may concentrate near any of the vortices, and infinitely many vortices may accumulate at the wall. We ask whether every such measure generates a global mild solution, whether the interior trace determines it uniquely, and whether the scaled vorticity norms decay without moment assumptions.

We write~$\norm{\cdot}_q$ for the~$L^q$ norm. On~$L^{2,\infty}(H)$ we take~$\norm{\cdot}_{2,\infty}$ to be the Banach norm dual to~$L^{2,1}(H)$ and use the weak-star topology for this dual pair. To express the boundary condition in terms of the vorticity, define
\begin{equation}\label{eq:gamma}
 P_h(b)=\frac{h}{\pi(b^2+h^2)}\,,\quad
 \gamma[\nu](b)=\int_H P_{y_2}(b-y_1)\dd\nu(y)\,,\quad h>0\,.
\end{equation}
In particular~$\norm{\gamma[\nu]}_1\le\tv\nu$. Put
\begin{equation*}
 L^1_\perp(H)=\ker\big(\gamma:L^1(H)\to L^1(\R)\big)\,.
\end{equation*}
For~$f\in L^1(H)\cap L^{4/3}(H)$ the tangential and normal traces of~$K_H f$ are~$\gamma[f]$ and zero, respectively. Thus the no-slip condition is~$\omega(t)\in L^1_\perp(H)$ for~$t>0$. We prescribe no separate boundary value for~$\omega$.

Let~$S(t)$ denote the Stokes semigroup for the vorticity. Its kernel and its action on divergences are given in~\eqref{eq:stokeskernel}--\eqref{eq:source}. We use the definition of a mild solution due to Dalibard and Gallay~\cite{DG}.

\begin{definition}\label{def:mild}
Let~$I\subset(0,\infty)$ be an interval. A function~${\omega\in C(I;L^1_\perp(H)\cap L^{4/3}(H))}$ is a mild solution on~$I$ if, with~$u(t)=K_H\omega(t)$,
\begin{equation}\label{eq:mild}
 \omega(t)=S(t-t_0)\omega(t_0)
       -\int_{t_0}^t S(t-s)\dv\big(u(s)\omega(s)\big)\dd s
\end{equation}
for every~$t_0,t\in I$ with~$t_0<t$.
\end{definition}

By~\eqref{eq:hls},~$\omega(t)\in L^{4/3}(H)$ implies~$u(t)\in L^4(H)$. Thus~$u(t)\omega(t)\in L^1(H)^2$. For a mild solution with trace~\eqref{eq:trace} and~$\sup_{0<t\le T}t^{1/4}\norm{\omega(t)}_{4/3}<\infty$ for some~$T>0$, Lemma~\ref{lem:integral} justifies the passage to~$t_0=0$ in~\eqref{eq:mild}.

In~$\M(\overline H)=C_0(\overline H)^*$ we extend~$\mu$ by zero to the wall. We denote by~$\delta_0$ the unit point mass at zero on~$\R$. Our first result answers the existence question of Giga~\cite{Giga} with the initial condition~\eqref{eq:trace}.

\begin{theorem}[Global well-posedness and decay]\label{thm:main}
Let~$\mu\in\M(H)$.
\begin{enumerate}[label=\textup{(\roman*)}]
\item There is a unique global mild solution~$\omega_\mu$ with interior trace~\eqref{eq:trace}. If a mild solution~$\omega$ on~$(0,T)$ satisfies
\begin{equation}\label{eq:seq}
 \omega(t_n)\dd x\weakstar\mu\quad\text{in }\M(H)
 \quad\text{for some sequence }t_n\downarrow0\,,
\end{equation}
then~$\omega=\omega_\mu$ on~$(0,T)$.
\item The velocity~$u_\mu=K_H\omega_\mu$ solves~\eqref{eq:NS} at positive times and converges weak-star to~$K_H\mu$ in~$L^{2,\infty}(H)$ as~$t\downarrow0$. On the closed half-plane,
\begin{equation}\label{eq:measure}
 \omega_\mu(t,x)\dd x\weakstar\mu-\gamma[\mu](x_1)\dd x_1\otimes\delta_0(\mathrm dx_2)
 \quad\text{in }\M(\overline H)\quad(t\downarrow0)\,.
\end{equation}
For every~$1\le q\le\infty$,
\begin{equation}\label{eq:main}
 \lim_{t\downarrow0}t^{1-1/q}\norm{\omega_\mu(t)-S(t)\mu}_q=0\,.
\end{equation}
\item For~$M=1+\tv\mu$ and~$1\le q\le\infty$,
\begin{align}
 \sup_{t>0}\big(t^{1-1/q}\norm{\omega_\mu(t)}_q+
 \norm{u_\mu(t)}_{2,\infty}+\sqrt t\,\norm{u_\mu(t)}_\infty\big)&\le C_q(M)\,,\label{eq:uniform}\\
 \lim_{t\to\infty}\big(t^{1-1/q}\norm{\omega_\mu(t)}_q+
 \norm{u_\mu(t)}_{2,\infty}+\sqrt t\,\norm{u_\mu(t)}_\infty\big)&=0\,.\label{eq:decay}
\end{align}
\end{enumerate}
\end{theorem}

Estimate~\eqref{eq:decay} answers the decay question of Abe~\cite{Abe}. When the datum is fixed, we write~$\omega=\omega_\mu$ and~$u=u_\mu$. Since~$\int_\R P_h=1$, we have~$\int_H\omega(t)=\int_\R\gamma[\omega(t)]=0$ for~$t>0$. The wall measure in~\eqref{eq:measure} has mass~$-\mu(H)$ and accounts for the difference between the positive-time mass and the interior trace. Its contribution to the limiting~$L^1$ norm is given below.

Write the atomic part of~$\mu$ as~$\sum_j\alpha_j\delta_{z_j}$ with distinct~$z_j\in H$ and nonzero circulations~$\alpha_j$, where~$\delta_z$ denotes the unit point mass at~$z\in H$. Let~$\ga_t(b)=(4\pi t)^{-1/2}\exp(-b^2/(4t))$ and~${G_t(x)=\ga_t(x_1)\ga_t(x_2)}$ denote the heat kernels on~$\R$ and~$\R^2$, respectively.

\begin{corollary}\label{cor:limits}
The exact short-time limits are
\begin{align}
 \lim_{t\downarrow0}\norm{\omega(t)}_1
   &=\tv\mu+\norm{\gamma[\mu]}_1\,,\label{eq:masslimit}\\
 \lim_{t\downarrow0}t^{1-1/q}\norm{\omega(t)}_q
   &=\norm{G_1}_{L^q(\R^2)}\norm{(\alpha_j)_j}_{\ell^q}\,,\quad 1<q\le\infty\,.\label{eq:qlimit}
\end{align}
The sequence norm is zero if there are no atoms.
\end{corollary}

For~$\mu=\alpha\delta_z$,~\eqref{eq:masslimit} gives~$\lim_{t\downarrow0}\norm{\omega(t)}_1=2|\alpha|$. For~$q>1$, only the atoms enter~\eqref{eq:qlimit}.

To state the stability estimates, let~$0<T\le\infty$ and write~$\mathcal V_T^q$ for the space of continuous~$L^q(H)$-valued functions on~$(0,T]$, with~$(0,\infty)$ understood when~$T=\infty$, for which
\begin{equation}\label{eq:Vnorm}
 \norm f_{\mathcal V_T^q}=\sup_{0<t\le T} t^{1-1/q}\norm{f(t)}_q<\infty\,.
\end{equation}
For~$T=\infty$ the supremum is over finite positive times. By the strong continuity of the Stokes evolution and~\eqref{eq:basebounds},~$S(\cdot)\nu\in\mathcal V_T^{4/3}$ for each~$\nu\in\M(H)$. The expression
\begin{equation}\label{eq:dist}
 d_T(\nu,\eta)=\norm{S(\cdot)(\nu-\eta)}_{\mathcal V_T^{4/3}}
\end{equation}
defines a distance induced by a norm on~$\M(H)$ since Lemma~\ref{lem:linear} gives the interior trace of~$S(t)\nu$ in the sense of~\eqref{eq:trace}.

\begin{theorem}[Dependence on the initial vorticity]\label{thm:second}
Let~$\mu\in\M(H)$.
\begin{enumerate}[label=\textup{(\roman*)}]
\item For~$0<T\le\infty$, the map~$\mu\mapsto\omega_\mu$ is locally real analytic from~$\M(H)$ with the total variation norm into~$\mathcal V_T^q$ for~$1\le q\le\infty$. The velocity depends locally real analytically on~$\mu$ in the supremum norm in time with values in~$L^{2,\infty}(H)$.

With~$d_T$ as the distance on the data, the vorticity map is locally real analytic into~$\mathcal V_T^q$ for~$4/3\le q\le\infty$, and~$\mu\mapsto\omega_\mu-S(\cdot)\mu$ is locally real analytic into~$\mathcal V_T^q$ for~$1\le q\le\infty$.
\item Set~$M=1+\tv\mu$. There are~$\epsilon(M)>0$,~$C(M)<\infty$ and~$T(\mu)>0$ such that for all~$\nu,\eta\in\M(H)$ with~$\tv{\nu-\mu},\tv{\eta-\mu}\le\epsilon(M)$,
\begin{align}
 \sup_{0<t\le T(\mu)}\Big(&\norm{\omega_\nu(t)-\omega_\eta(t)}_1+
 t^{1/4}\norm{\omega_\nu(t)-\omega_\eta(t)}_{4/3}\notag\\
 &+\norm{u_\nu(t)-u_\eta(t)}_{2,\infty}\Big)\le C(M)\tv{\nu-\eta}\,.\label{eq:stability}
\end{align}
\end{enumerate}
\end{theorem}

The radius and the constant in~\eqref{eq:stability} depend only on~$M$. The common time may depend on the location of the atoms and the distribution of the atomless part. In Sect.~\ref{sec:stable} we show that the restriction~$q\ge4/3$ for the full vorticity in the~$d_T$ topology is sharp.

The first nonzero term in the expansion of the Stokes kernel at source height zero is quadratic in the height. The corresponding vorticity and velocity profiles have the same coefficient. Let~$\M_2(H)$ consist of the measures~$\mu\in\M(H)$ with finite norm~$\int_H(1+y_2^2)\dd|\mu|(y)$. Let~$|D_1|$ denote the Fourier multiplier with symbol~$|\xi_1|$ in the horizontal variable and set
\begin{equation}\label{eq:Psi}
 \Psi=(\partial_2-|D_1|)\partial_2G_1\big|_H\,.
\end{equation}

\begin{theorem}[Large-time profiles]\label{thm:profile}
Let~$\mu\in\M_2(H)$. Then~$u_\mu\in L^2((0,\infty)\times H)$. Set
\begin{equation}\label{eq:cmu}
 c_\mu=\int_H y_2^2\dd\mu(y)+2\int_0^\infty\!\int_H u_{\mu,1}(s,y)u_{\mu,2}(s,y)\dd y\dd s\,.
\end{equation}
As~$t\to\infty$, we have
\begin{align}
 t^2\omega_\mu(t,\sqrt t\,\cdot)&\longrightarrow c_\mu\Psi
    \quad\text{in }L^1(H)\cap L^\infty(H)\,,\label{eq:profile}\\
 t^{3/2}u_\mu(t,\sqrt t\,\cdot)&\longrightarrow c_\mu K_H\Psi
    \quad\text{in }L^2(H)\cap L^\infty(H)\,,\label{eq:velocityprofile}\\
 t\norm{u_\mu(t)}_2&\longrightarrow\frac{|c_\mu|}{8\sqrt\pi}
    \,.\label{eq:energyprofile}
\end{align}
The map~$\mu\mapsto c_\mu$ is real analytic on~$\M_2(H)$. For a point vortex~$\mu=\alpha\delta_{(a,h)}$ we have~$c_\mu=h^2c(\alpha)$, where~$c$ is odd and real analytic on~$\R$ with~$c'(0)=1$.
\end{theorem}

Only the vertical moment enters the hypothesis. For a point vortex,~$c(\alpha)=\alpha+O(\alpha^3)$ near zero. Both~$\norm{\omega_\mu(t)}_1$ and~$\norm{u_\mu(t)}_2$ have order~$t^{-1}$ outside the discrete zero set of~$c$, which is independent of the position of the vortex.

A weak-star limit in~$\M(H)$ has finite total variation. If we test only against functions in~$C_c^\infty(H)$, we can admit more singular data. We define~$S(t)\dv F_0$ by~\eqref{eq:source}.

\begin{theorem}[Distributional initial vorticity]\label{thm:dist}
Let~$\mu\in\M(H)$ and~$F_0\in L^1(H)^2$ satisfy
\begin{equation}\label{eq:distinput}
 \lim_{t\downarrow0}t^{1/4}\norm{S(t)\dv F_0}_{4/3}=0\,.
\end{equation}
There is a unique global mild solution~$\omega$ satisfying
\begin{equation*}
 \omega(t)\longrightarrow\mu+\dv F_0\quad\text{in }\mathcal D'(H)
 \quad(t\downarrow0)\,,\qquad
 \sup_{0<t\le1}t^{1/4}\norm{\omega(t)}_{4/3}<\infty\,.
\end{equation*}
The same uniqueness holds if the distributional limit is prescribed only along a sequence tending to zero. Moreover,
\begin{equation}\label{eq:distlimit}
 \lim_{t\downarrow0}t^{1-1/q}\norm{\omega(t)-S(t)\mu-S(t)\dv F_0}_q=0
 \quad(1\le q\le\infty)\,.
\end{equation}
\end{theorem}

Appendix~\ref{sec:dist} gives a smooth initial density of infinite total variation covered by Theorem~\ref{thm:dist}.

We describe the proof. Let~$E$ denote extension by zero from~$H$ to~$\R^2$ and~$J$ restriction to~$H$. Write~$Kf=k*f$ for the Biot--Savart operator on~$\R^2$. For~$\omega(t)\in L^1_\perp(H)\cap L^{4/3}(H)$ and~$u=K_H\omega$, we have~$Eu=K(E\omega)$ by~\eqref{eq:compatible}. We set
\begin{equation}\label{eq:remainderintro}
 a_\mu(t)=ES(t)\mu\,,\quad W(t)=E\omega(t)\,,\quad w(t)=W(t)-a_\mu(t)\,.
\end{equation}
The critical norm of~$w$ is~$\sup_{0<t\le T}t^{1/4}\norm{w(t)}_{4/3}$. We seek a continuous~$L^{4/3}(\R^2)$-valued remainder on~$(0,T]$ for which this norm tends to zero as~$T\downarrow0$, that is,~$w\in X_T^0$ in the notation of Sect.~\ref{sec:critical}. The equation for~$w$ is
\begin{equation}\label{eq:perturbation}
 (I+\D_H L_{a_\mu})w=-\D_H B(a_\mu,a_\mu)-\D_H B(w,w)\,.
\end{equation}
The flux~$B(f,h)$ and the linearization~$L_f h$ of~$B(f,f)$ are given in~\eqref{eq:flux}. The operator~$\D_H$ integrates the divergence of the restricted flux against the Stokes semigroup in~$H$ and extends the result by zero, as in~\eqref{eq:duhamel}.

Suppose first that~$\mu=\alpha\delta_z+\mu_c$, where~$\mu_c$ has no atoms. By Lemma~\ref{lem:linear},~$a_{\mu_c}\in X_T^0$. Its critical norm can decay more slowly than every positive power of~$T$ by Example~\ref{ex:slow}. The leading terms in the flux due to the point vortex are~$(Kg)w$ and~$(Kw)g$, where~$g(t)=\alpha G_t(\cdot-z)$. For each of the two corresponding integrals the critical estimate contains the factor
\begin{equation*}
 t^{1/4}\int_0^t(t-s)^{-3/4}s^{-1/2}\dd s=\mathrm B\Big(\frac12,\frac14\Big)\,.
\end{equation*}
Shortening the time interval therefore leaves an order-one factor for each term.

For fixed~$z\in H$, the flux~$L_gw$ is concentrated near~$z$ at small times. The source derivative of the boundary correction gains a factor~$(\sqrt t+y_2)^{-1}$ by~\eqref{eq:K2}. Lemma~\ref{lem:wall} then allows us to replace~$\D_H L_g$ by~$\D L_g$ up to an error tending to zero in operator norm, where~$\D$ is the whole-plane heat integral in~\eqref{eq:duhamel}.

In similarity variables,~$\D L_g$ becomes the integral operator~$\A$ in~\eqref{eq:history}. By Lemma~\ref{lem:gain}, the values~$f$ of~$\A^2 h$ have zero integral and satisfy~$(1+|\xi|^2)f\in L^2(\R^2)$ in the similarity variable~$\xi$. Gallay and Wayne~\cite{GW} proved exponential decay of the linearized evolution on this weighted space of functions of integral zero. We use this decay to solve the forced equation on the entire past time interval. The identity~\eqref{eq:inverseformula} then gives the inverse on the original critical space.

For a general measure, let~$A_j=\D L_{g_j}$ with~$g_j(t)=\alpha_j G_t(\cdot-z_j)$. In view of~\eqref{eq:atoms} and Lemma~\ref{lem:wall}, it remains to invert~$I+\sum_j A_j$ for small~$T$. We use the approximate inverse
\begin{equation*}
 I+\sum_j\big((I+A_j)^{-1}-I\big)\,.
\end{equation*}
Multiplication on either side by~$I+\sum_j A_j$ leaves error terms containing~$A_iA_j$ with~$i\ne j$. For each fixed pair the operator norm tends to zero as~$T\downarrow0$. Lemma~\ref{lem:cross} also gives~${\norm{A_iA_j}\le C|\alpha_i\alpha_j|}$ independently of the distance between the centres. Summability of~$(|\alpha_j|)_j$ allows us to bound the tail before choosing~$T$ for the remaining finitely many pairs.

Since~$Kg_j$ is tangent to the level circles of~$g_j$, the flux~$(Kg_j)g_j$ has zero divergence. This cancellation survives restriction to~$H$ since the Stokes kernel vanishes at~$y_2=0$. Estimating the remaining products in Lemma~\ref{lem:forcing} gives~$\D_H B(a_\mu,a_\mu)\in X_T^0$. We obtain~$w$ by contraction. Returning to the integral equation gives~$\norm{w(t)}_1\to0$. This identifies the wall measure through~\eqref{eq:layer}. Since~$\omega(t)\in L^1_\perp(H)$ for~$t>0$, Abe's result~\cite{Abe} gives global continuation.

The inverse in~\eqref{eq:perturbation} gives uniqueness once the remainder belongs to~$X_T^0$. To derive this property from the trace, we bound any mild solution from its vorticity at a positive time~$a$. The velocity~$u(a)$ may have infinite kinetic energy, so we translate~$a$ to zero and subtract its Stokes evolution as in~\eqref{eq:vh}. The right-hand side of the energy inequality~\eqref{eq:en} is at most a constant times~$(1+Y(s))/s$, where~$Y(s)$ is the energy of the difference at elapsed time~$s$. If the energy attains a large maximum~$Y_*$, we use the time shift~\eqref{eq:shiftchoice} with~$M=Y_*$. The upper bound~\eqref{eq:dissupper} for the dissipation of the shifted difference is~$O(\sqrt{Y_*\log Y_*})$. Stokes smoothing and the spectral estimate~\eqref{eq:high} give the lower bound~\eqref{eq:disslower} by a positive constant times~$\sqrt{Y_*}\log Y_*$ on the same interval. These bounds control~$Y_*$ in terms of~$\norm{\omega(a)}_1$ alone. We then estimate the nonlinear term in tensor form away from the observation time and in vorticity form near it.

This estimate allows us to pass from~\eqref{eq:seq} to the integral equation at time zero. We rescale about points where the difference from the Stokes solution could contribute to the scaled~$L^\infty$ norm. In the interior, at most one atom survives, and whole-plane uniqueness identifies the limit. Near the wall, the limiting linear term is zero. The velocity of the limit has bounded energy, and the integral equation gives strong convergence to zero in~$L^2$ at the initial time. The energy identity then rules out a nonzero limit.

To prove analytic dependence we invert the linearization along the solution, first near zero and then on successive positive-time intervals. Decay permits inversion on the remaining infinite interval. The first normal source derivative of the Stokes kernel vanishes at the wall. The second gives both terms in~\eqref{eq:cmu}. To prove~\eqref{eq:velocityprofile}, we compute the~$L^2$ norm of the weak limit of the rescaled velocity by Plancherel's theorem. This norm agrees with the limit in~\eqref{eq:energyprofile}.

The paper is organized as follows. In Sect.~\ref{sec:wall}, we derive the Stokes estimates and invert the Oseen linearization for a countable family of vortices. In Sect.~\ref{sec:wellposedness}, we construct the global solution, identify its initial traces and prove uniform bounds and decay. We then recover the interior trace from a sequence, prove uniqueness and establish the dependence on the initial vorticity. In Sect.~\ref{sec:profile}, we derive the large-time profiles. Appendix~\ref{sec:dist} treats distributional initial vorticity.

\noindent\textbf{Notation.} We write~$B(z,d)$ for the open ball of centre~$z$ and radius~$d$, and~$\ind_D$ for the indicator of a set~$D$. We use~$\mathrm B$ for the beta function. The letters~$C$ and~$c$ denote positive constants which may change from line to line. Subscripts indicate dependence on parameters.

\section{Stokes estimates and Oseen linearization}\label{sec:wall}

Two properties of the no-slip problem allow us to work on the whole plane. For vorticities in~$L^1_\perp(H)\cap L^{4/3}(H)$, extension by zero identifies the half-plane velocity with the whole-plane Biot--Savart integral. For fluxes supported away from the wall, differentiation in the source variable improves the decay of the boundary correction. We use this gain in Sect.~\ref{sec:local} to compare the Stokes and heat integrals near each vortex.

\subsection{The Stokes kernel and the initial trace}

The extension and restriction operators~$E$ and~$J$ introduced in Sect.~\ref{sec:intro} act also on measures and vector fields. The Hardy--Littlewood--Sobolev inequality for~$Kf=k*f$ and odd reflection across~$\partial H$ give
\begin{equation}\label{eq:hls}
 \norm{Kf}_{2r/(2-r)}\le C_r\norm f_r\,,\quad
 \norm{K_H h}_{2r/(2-r)}\le C_r\norm h_r\,,\quad 1<r<2\,.
\end{equation}
The weak Young inequality gives~$\norm{K_H\nu}_{2,\infty}\le C\tv{\nu}$ for finite measures.

For~$f\in L^1(H)\cap L^{4/3}(H)$ the traces of the two components of~$K_Hf$ are~$\gamma[f]$ and zero. For smooth compactly supported data this follows by evaluating the kernel on the boundary. To pass to the limit, approximate in both norms. The velocities converge in~$L^4$ by~\eqref{eq:hls}, and their first derivatives converge in~$L^{4/3}$ by the Calder\'on--Zygmund inequality applied to the odd extensions. The local Sobolev trace thus agrees with the limit obtained from~$\norm{\gamma[f]}_1\le\norm f_1$.

In particular, if~$f\in L^1_\perp(H)\cap L^{4/3}(H)$, then
\begin{equation}\label{eq:compatible}
 E K_H f=K Ef\quad\text{on }\R^2\,.
\end{equation}
Indeed, the zero velocity trace implies that~$E K_Hf$ has zero divergence and curl~$Ef$ distributionally, with no boundary measure. Its difference from~$K Ef$ is harmonic and belongs to~$L^4(\R^2)$, hence vanishes. Dalibard and Gallay~\cite{DG} used this identity for compatible vorticities.

For~$h=y_2>0$, the vorticity kernel of the Stokes semigroup~\cite{Abe,DG} is given by
\begin{align}
 \K(x,y,t)&=G_t(x-y)+\K_2(x,y,t)\,,\quad
 \K_2(x,y,t)=-G_t(x-y^*)-\K_0(x,y,t)\,,\label{eq:stokeskernel}\\
 \K_0(x,y,t)&=\int_0^h -2\ga_t'(x_2+s)
       (\ga_t*P_{h-s})(x_1-y_1)\dd s\,.\label{eq:poissonkernel}
\end{align}
The convolution in~\eqref{eq:poissonkernel} is horizontal, with~$P_0=\delta_0$. For~$\nu\in\M(H)$ and~$F\in L^1(H)^2$, the two operators we use are
\begin{align}
 S(t)\nu(x)&=\int_H\K(x,y,t)\dd\nu(y)\,,\label{eq:St}\\
 S(t)\dv F(x)&=-\int_H\nabla_y\K(x,y,t)\cdot F(y)\dd y\,.\label{eq:source}
\end{align}
In particular the derivative in~\eqref{eq:source} is in the source variable. For fixed~$t>0$ and~$x\in H$, the kernel~$\K(x,\cdot,t)$ belongs to~$C_0(H)$.

We recall the following properties of the Stokes semigroup from~\cite{Abe,DG}. The functions~$S(t)\nu$ and~$S(t)\dv F$ in~\eqref{eq:St}--\eqref{eq:source} belong to~$L^1_\perp(H)$ and are strongly continuous for~$t>0$ in~$L^1\cap L^{4/3}$. The restriction of~$S$ to~$L^1_\perp$ is strongly continuous at zero. For~$1\le q\le\infty$,
\begin{equation}\label{eq:basebounds}
 \norm{S(t)\nu}_q\le C_q t^{-1+1/q}\tv\nu\,,\quad
 \norm{S(t)\dv F}_q\le C_q t^{-3/2+1/q}\norm F_1\,.
\end{equation}
For~$a,b>0$ and the same data, we have
\begin{equation}\label{eq:combine}
 S(a)S(b)\nu=S(a+b)\nu\,,\quad S(a)S(b)\dv F=S(a+b)\dv F\,.
\end{equation}
For the second identity, first take~$F\in C_c^\infty(H)^2$ and then apply~\eqref{eq:basebounds} by density. For the first, approximate each point mass in~$H$ by smooth densities. The bound on~$\nabla_y\K$ in~$L^1$, obtained from~\eqref{eq:K2} and the free heat kernel, gives convergence in~$L^1$ at fixed positive time. Integration against~$\nu$ proves the identity.

For the boundary correction~$\K_2$, a derivative in~$y$ gains a factor~$(\sqrt t+y_2)^{-1}$. We also need the smoothing estimate for~$S(t)\dv$ with values in~$L^\infty$.

\begin{lemma}\label{lem:kernel}
For~$j=0,1$ and~$1\le q\le\infty$,
\begin{equation}\label{eq:K2}
 \norm{\nabla_y^j\K_2(\cdot,y,t)}_q
 \le C_q t^{-(1-1/q)/2}(\sqrt t+y_2)^{-1+1/q-j}\,.
\end{equation}
For~$1\le r\le q\le\infty$ with~$r<\infty$ one has
\begin{equation}\label{eq:smoothing}
 \norm{S(t)\dv F}_q\le C_{r,q}\, t^{-1/2-1/r+1/q}\norm F_r\,.
\end{equation}
\end{lemma}

\begin{proof}
At~$t=1$ the pointwise bounds of~\cite{DG} read
\begin{equation}\label{eq:kernelpoint}
 \abs{\nabla_y^j\K_2(x,y,1)}
 \le C e^{-x_2^2/5}\frac{(1+y_2)^{1-j}}{(x_1-y_1)^2+(1+y_2)^2}\,,\quad j=0,1\,.
\end{equation}
Integration in~$x$ gives~\eqref{eq:K2} at unit time. To see how the normal derivative removes the factor~$1+y_2$, set~$V_\ell=\ga_1*P_\ell$ in~\eqref{eq:poissonkernel}. Differentiation in~$h$ gives both the integral with~$\partial_\ell V_{h-s}$ and the endpoint term~$-2\ga_1'(x_2+h)\ga_1(x_1-y_1)$. The latter has a Gaussian tail in~$h$. For the integral we use~${\norm{\partial_\ell V_\ell}_q\le C_q(1+\ell)^{-2+1/q}}$. For~$\ell\ge1$ this follows by differentiating~$P_\ell$. For~$0\le\ell\le1$ use~$\partial_\ell V_\ell=-P_\ell*|D|\ga_1$, where~$|D|$ has symbol~$|\xi|$ for~$\mathcal F f(\xi)=\int_\R e^{-ib\xi}f(b)\dd b$. The function~$|D|\ga_1$ is bounded and integrable since~$|\xi|e^{-\xi^2}$ is integrable and its second distributional derivative is a finite measure. Splitting the integral at~$s=h/2$ and using Gaussian decay for~$s>h/2$ gives the asserted rate.

For~\eqref{eq:smoothing}, Young's inequality handles the free heat kernel. For the correction, apply horizontal Young at each height~$y_2$ in~\eqref{eq:kernelpoint} with~$j=1$ and~$1/a=1-1/r+1/q$. Its contribution to the horizontal~$L^q$ norm at~$x_2$ is bounded by
\begin{equation*}
 C e^{-x_2^2/5}\int_0^\infty(1+y_2)^{-2+1/a}\norm{F(\cdot,y_2)}_{L^r(\R)}\dd y_2\,.
\end{equation*}
The weight belongs to~$L^{r'}(0,\infty)$ because~$-2+1/a\le-1$ and~$r'>1$, including~$r'=\infty$. H\"older's inequality and the Gaussian in~$x_2$ give the bound. For~$r>1$ the bound on~$L^1\cap L^r$ extends by density to~$L^r$. Both estimates scale by~$\K(x,y,t)=t^{-1}\K(x/\sqrt t,y/\sqrt t,1)$.
\end{proof}

The wall layer has thickness of order~$\sqrt t$ and horizontal profile~$-\gamma[\mu]$. It may affect the limiting~$L^1$ norm. For~$q>1$, only the interior atoms enter the scaled limit.

\begin{lemma}\label{lem:linear}
Let~$\mu\in\M(H)$ with atomic part~$\sum_j\alpha_j\delta_{z_j}$ as in Corollary~\ref{cor:limits}. As~$t\downarrow0$,
\begin{align}
 &\norm{S(t)\mu-J(G_t*E\mu)+2\ga_t(x_2)\gamma[\mu](x_1)}_{L^1(H)}\longrightarrow0\,,\label{eq:layer}\\
 &t^{1-1/q}\Big\|ES(t)\mu-\sum_j\alpha_j G_t(\cdot-z_j)\Big\|_{L^q(\R^2)}
        \longrightarrow0\,,\quad 1<q\le\infty\,.\label{eq:atoms}
\end{align}
\end{lemma}

\begin{proof}
We prove the expansion~\eqref{eq:layer} of Dalibard and Gallay~\cite{DG} directly. Put~$\rho_t(x_2,s)=-2\ga_t'(x_2+s)$ for~$x_2,s>0$. This nonnegative kernel has marginals~$2\ga_t(x_2)$ and~$2\ga_t(s)$. By~\eqref{eq:poissonkernel}, the~$L^1(H)$ distance from~$\K_0(\cdot,y,t)$ to~$2\ga_t(x_2)P_h(x_1-y_1)$ is at most
\begin{equation*}
 \int_0^\infty 2\ga_t(s)\norm{\ind_{\{s<h\}}(\ga_t*P_{h-s})-P_h}_{L^1(\R)}\dd s\,,
\end{equation*}
where the first term inside the norm is set to zero for~$s\ge h$. For~$0<s<h/2$ the norm is bounded by~$C(\sqrt t+s)/h$. Indeed,~$\norm{\partial_b P_\ell}_1+\norm{\partial_\ell P_\ell}_1\le C/\ell$, and the first absolute moment of~$\ga_t$ is of order~$\sqrt t$. For all~$s$ the norm is at most~$2$. The integral is thus bounded by~$C\min(1,\sqrt t/h)$. The reflected Gaussian has mass at most~$C e^{-ch^2/t}$ in~$H$. Both bounds tend to zero for every~$y\in H$ and are uniformly bounded, so integration against~$|\mu|$ proves~\eqref{eq:layer}.

For~\eqref{eq:atoms}, the scaled norm of~$ES(t)\mu-G_t*E\mu$ is at most
\begin{equation*}
 C_q\int_H\bigg[\Big(1+\frac{y_2}{\sqrt t}\Big)^{-1+1/q}+e^{-c y_2^2/t}\bigg]\dd|\mu|(y)
\end{equation*}
by~\eqref{eq:K2} in~$H$ and a Gaussian tail bound outside~$H$. This tends to zero even if the support accumulates at the wall.

It remains to treat~$\nu=E(\mu-\sum_j\alpha_j\delta_{z_j})$. The quantity~$\sup_x|\nu|(B(x,r))$ tends to zero as~$r\downarrow0$. Otherwise tightness gives a sequence of shrinking balls with converging centres and mass bounded below, producing an atom of~$|\nu|$. For each~$A>0$,
\begin{equation*}
 t\norm{G_t*\nu}_\infty\le C\sup_x|\nu|(B(x,A\sqrt t))+Ce^{-A^2/4}\tv\nu\,.
\end{equation*}
Letting~$t\downarrow0$ and then~$A\to\infty$ gives the assertion for~$q=\infty$. Interpolation with the uniform~$L^1$ bound concludes the proof.
\end{proof}

\begin{example}\label{ex:slow}
Fix~$z\in H$ and~$0<R<z_2$. With~$\varrho=|x-z|$ the density
\begin{equation*}
 \frac{\ind_{\{0<\varrho<R/e\}}}{\varrho^2\log^2(R/\varrho)}
\end{equation*}
defines an atomless measure~$\nu$ with~$\nu(B(z,r))=2\pi/\log(R/r)$ for~$r\le R/e$. For small~$t$, restricting the heat integral to~$B(z,\sqrt t)$ gives a lower bound~$c/(t\log(R/\sqrt t))$ throughout the same ball. Since the support is a positive distance from the wall, the scaled~$L^{4/3}$ norm of the correction in~$H$ is~$O(t^{1/8})$ by~\eqref{eq:K2}. Thus~$t^{1/4}\norm{S(t)\nu}_{4/3}\ge c'/\log(R/\sqrt t)$ for all sufficiently small~$t$. A power rate in~\eqref{eq:atoms} would exclude such data.
\end{example}

\subsection{The integral equation at time zero}\label{sec:critical}

We compare the Stokes and heat evolutions on the same space of fluxes. From now on we take~$p=4/3$. By~\eqref{eq:hls}, a vorticity in~$L^p$ induces a velocity in~$L^4$, so their product belongs to~$L^1$.

For~$0<T<\infty$, let~$X_T$ and~$Y_T$ consist of continuous functions on~$(0,T]$ with values in~$L^p(\R^2)$ and~$L^1(\R^2)^2$, respectively, with finite norms
\begin{equation}\label{eq:spaces}
 \xt h=\sup_{0<t\le T}t^{1/4}\norm{h(t)}_p\,,\quad
 \yt F=\sup_{0<t\le T}\sqrt t\,\norm{F(t)}_1\,.
\end{equation}
We denote by~$X_T^0,Y_T^0$ the closed subspaces on which the quantities under the suprema tend to zero at the origin. Define
\begin{align}
 B(f,h)&=(Kf)h\,,\quad L_f h=B(f,h)+B(h,f)\,,\label{eq:flux}\\
 \D F(t)&=\int_0^t e^{(t-s)\Delta}\dv F(s)\dd s\,,\quad
 \D_H F(t)=E\int_0^t S(t-s)\dv JF(s)\dd s\,.\label{eq:duhamel}
\end{align}
In particular, both operators act on whole-plane fluxes. The restriction in~$\D_H$ precedes the source derivative, which is always interpreted by~\eqref{eq:source}.

For~$\D_*=\D$ or~$\D_H$ we have
\begin{equation}\label{eq:bilinear}
 \yt{B(f,h)}\le C\xt f\xt h\,,\quad
 \xt{\D_* F}+\sup_{0<t\le T}\norm{\D_* F(t)}_1\le C\yt F\,.
\end{equation}
The first estimate follows from~\eqref{eq:hls}. For the second, apply~\eqref{eq:basebounds} or its heat kernel counterpart and use the beta integral
\begin{equation}\label{eq:beta}
 t^{1-1/q}\int_0^t(t-s)^{-3/2+1/q}s^{-1/2}\dd s
   =\mathrm B\Big(\frac12,\frac1q-\frac12\Big)\,,\quad 1\le q<2\,.
\end{equation}
The integrals in~\eqref{eq:duhamel} are continuous for~$t>0$ with values in~$L^1\cap L^p$. On compact time intervals away from zero, the part with~$0<t-s<\varepsilon$ is uniformly~$O(\varepsilon^{1/q-1/2})$ in~$L^q$ for~$q=1,p$. Strong continuity and dominated convergence apply to the rest. Using the norms in~\eqref{eq:spaces} and applying~\eqref{eq:bilinear} with~$T$ replaced by~$t$ shows that~$F\in Y_T^0$ implies
\begin{equation}\label{eq:vanish}
 \D_*F\in X_T^0\,,\quad \norm{\D_*F(t)}_1\longrightarrow0\,.
\end{equation}
In particular~$B(f,h)\in Y_T^0$ if either factor belongs to~$X_T^0$ and the other to~$X_T$.

With~$a_\mu$ as in~\eqref{eq:remainderintro}, we solve the equation
\begin{equation}\label{eq:integral}
 W=a_\mu-\D_H B(W,W)
\end{equation}
in~$X_T$, without imposing any compatibility condition on the iterates.

\begin{lemma}\label{lem:integral}
Every solution of~\eqref{eq:integral} in~$X_T$ is the zero extension of a mild solution on~$(0,T]$. Conversely, if a mild solution~$\omega$ has interior trace~$\mu$ and~$E\omega\in X_T$, then~$W=E\omega$ satisfies~\eqref{eq:integral}.
\end{lemma}

\begin{proof}
The range of the right side in~\eqref{eq:integral} ensures that~$W=EJW$ and~$JW\in C((0,T];L^1_\perp\cap L^p)$. Identity~\eqref{eq:compatible} now gives~$JB(W,W)=(K_H JW)JW$. Splitting the time integral at any~$t_0\in(0,t)$ and applying~\eqref{eq:combine} yields~\eqref{eq:mild}.

For the converse we adapt the argument of Dalibard and Gallay~\cite{DG}. At fixed positive~$t$, the nonlinear integral in~\eqref{eq:mild} converges in~$L^1$ as~$t_0\downarrow0$ by~\eqref{eq:beta}. Thus~$S(t-t_0)\omega(t_0)$ has a strong limit~$b\in L^1_\perp$. Since
\begin{equation*}
 S(t)\omega(t_0)-b
 =S(t_0)\big(S(t-t_0)\omega(t_0)-b\big)+(S(t_0)-I)b\,,
\end{equation*}
the same holds for~$S(t)\omega(t_0)$. Its pointwise limit is~$S(t)\mu$ by the interior trace and~$\K(x,\cdot,t)\in C_0(H)$. This identifies~$b$ and proves~\eqref{eq:integral} by~\eqref{eq:compatible}.
\end{proof}

For~$q=1$, the right side of~\eqref{eq:beta} is independent of~$t$. Hence the estimate gives a uniform~$L^1$ bound on the nonlinear integral. To prove convergence to zero we shall use the cancellation of each vortex's self-interaction in Lemma~\ref{lem:forcing}.

\subsection{One point vortex and an atomless measure}

Consider first~$\mu=\alpha\delta_z+\mu_c$, where~$\mu_c$ has no atoms. Let~$\Omega_\alpha$ be the single-vortex solution of Dalibard and Gallay~\cite{DG}, translated and rescaled to~$z$. Write~$U_\alpha=K_H\Omega_\alpha$. Suppose that~$\omega$ is a mild solution with interior trace~$\mu$ and~$E\omega\in X_T$. Subtracting the positive-time formulas and using Lemma~\ref{lem:integral} to pass to time zero gives the equation for~$r=\omega-\Omega_\alpha$ and~$v=K_H r$,
\begin{equation}\label{eq:mixed}
 r(t)=S(t)\mu_c-\int_0^t S(t-s)\dv\big(U_\alpha r+v\Omega_\alpha+vr\big)(s)\dd s\,.
\end{equation}
By~\eqref{eq:hls}, both~$\norm{U_\alpha r}_1$ and~$\norm{v\Omega_\alpha}_1$ are bounded by~$C\norm{\Omega_\alpha}_p\norm r_p$. For~$q=p$, the time integral in~\eqref{eq:beta} gives the constant~$\mathrm B(1/2,1/4)$. We therefore retain both mixed terms in the linearization for arbitrary circulation.

To isolate the leading part of these terms, set
\begin{equation}\label{eq:oseen}
 g(t,x)=\alpha G_t(x-z)\,,\quad
 V(t,x)=Kg(t,x)=\frac{\alpha}{2\pi}\frac{(x-z)^\perp}{|x-z|^2}
 \big(1-e^{-|x-z|^2/(4t)}\big)\,,
\end{equation}
with the continuous value at~$z$. Then~$E\Omega_\alpha-g\in X_T^0$ by~\cite{DG} and the lower half-plane Gaussian tail. Also~$b=a_{\mu_c}\in X_T^0$ by Lemma~\ref{lem:linear}. With~$o=E\Omega_\alpha$ and~$\theta=Er-b=W-o-b$,~\eqref{eq:mixed} gives
\begin{equation}\label{eq:mixedw}
 (I+\D_H L_{o+b})\theta=-\D_H\big(L_o b+B(b,b)\big)-\D_H B(\theta,\theta)\,.
\end{equation}
The term independent of~$\theta$ belongs to~$X_T^0$ and tends to zero in~$L^1$. Moreover,~$\D_H L_{o+b-g}$ tends to zero in operator norm on~$X_T^0$ as~$T\downarrow0$. It remains to treat~$\D_H L_g$, whose flux is~$V\theta+gK\theta$. We first invert~$I+\D L_g$ on the whole plane and then estimate~$(\D_H-\D)L_g$.

\subsection{Inversion at a single Oseen vortex}\label{sec:inverse}

The free heat integral with the linearized flux regularizes its input in two different ways. Diffusion improves local integrability, and multiplication by the Oseen velocity improves decay at spatial infinity. In similarity variables two applications suffice to reach the weighted space in which the zero-mean linearized flow is exponentially stable.

\begin{proposition}\label{prop:inverse}
Let~$A_{\alpha,z}=\D L_g$ with~$g$ given by~\eqref{eq:oseen},~$z\in\R^2$ and~$\alpha\in\R$. On~$X_T^0$ the operator~$I+A_{\alpha,z}$ has a bounded two-sided inverse~$R_{\alpha,z}$. For every~$M<\infty$ and~$|\alpha|\le M$, the operator norms on~$X_T^0$ satisfy
\begin{equation}\label{eq:inversebound}
 \norm{A_{\alpha,z}}\le C|\alpha|\,,\quad
 \norm{R_{\alpha,z}}\le C_M\,,\quad
 \norm{R_{\alpha,z}-I}\le C C_M|\alpha|\,,
\end{equation}
uniformly in~$T>0$ and~$z\in\R^2$.
\end{proposition}

Put~$G=G_1$,~$v^G=KG$ and
\begin{equation}\label{eq:similarityoperators}
 \Phi f=\alpha(v^G f+G Kf)\,,\quad
 \LL=\Delta_\xi+\frac12\xi\cdot\nabla_\xi+1\,,\quad O(r)=e^{r\LL}\,.
\end{equation}
For~$\tau=\log(t/T)$ and~$\xi=(x-z)/\sqrt t$, define
\begin{equation*}
 \widehat h(\tau,\xi)=t\,h(t,z+\sqrt t\,\xi)\,.
\end{equation*}
This is an isometry from~$X_T^0$ onto~$\X=C_0((-\infty,0];L^p(\R^2))$, where vanishing is required only at~$-\infty$. Indeed,~$\norm{\widehat h(\tau)}_p=t^{1/4}\norm{h(t)}_p$, and translations and dilations act strongly continuously on~$L^p$.

Let~$a_r=1-e^{-r}$. At~$r>0$ the kernels are
\begin{align}
 O(r)f(\xi)&=\int_{\R^2} G_{a_r}(\xi-e^{-r/2}\eta)f(\eta)\dd\eta\,,\label{eq:ou}\\
 O(r)\dv F(\xi)&=e^{-r/2}\int_{\R^2}\nabla G_{a_r}(\xi-e^{-r/2}\eta)\cdot F(\eta)\dd\eta\,.\label{eq:oudiv}
\end{align}
The factor~$e^{-r/2}$ comes from the derivative on the input. Since the Biot--Savart kernel is homogeneous of degree~$-1$, we have
\begin{equation*}
 (L_g h)(s,z+\sqrt s\,\eta)
   =s^{-3/2}\big(\Phi\widehat h(\log(s/T))\big)(\eta)\,.
\end{equation*}
Changing variables by~$s=te^{-r}$ in~\eqref{eq:duhamel}, the time and area elements contribute~$s^2$, while the differentiated heat kernel contributes~$t^{-3/2}$. After multiplication by~$t$, the remaining factor is~$\sqrt{s/t}$. Thus the transform of~$A_{\alpha,z}$ is
\begin{equation}\label{eq:history}
 \A h(\tau)=\int_0^\infty P(r)h(\tau-r)\dd r\,,\quad
 P(r)f=O(r)\dv\Phi f\,,
\end{equation}
where we now write~$h$ for a function of similarity time.

For~$m\ge0$ set~$b(\xi)=(1+|\xi|^2)^{1/2}$ and~$\wt fqm=\norm{b^m f}_q$. Write~$L_m^q$ for the corresponding space on~$\R^2$. We use
\begin{equation*}
 Z=\Big\{f\in L_2^2:\int_{\R^2}f=0\Big\}\,,\quad
 \Z=C_0((-\infty,0];Z)\,.
\end{equation*}
We equip~$Z$ with the norm of~$L_2^2$, where the subscript denotes the weight exponent. In particular~$L_2^2\subset L^1\cap L^p$, so~$Z$ is closed and~$\Z$ embeds continuously in~$\X$.

\begin{lemma}\label{lem:gain}
The square~$\A^2$ maps~$\X$ boundedly into~$\Z$. Moreover~$P(r)$ maps~$Z$ into itself, with
\begin{equation}\label{eq:Pbound}
 \norm{P(r)}_{Z\to Z}\le C|\alpha| e^{-r/4}a_r^{-3/4}\,.
\end{equation}
\end{lemma}

\begin{proof}
Changing variables to~$\zeta=e^{-r/2}\eta$ in~\eqref{eq:oudiv} gives
\begin{equation*}
 O(r)\dv F=e^{r/2}\sum_{k=1}^2
   (\partial_kG_{a_r})*[F_k(e^{r/2}\,\cdot)]\,.
\end{equation*}
Use~$b(\xi)\le C b(\xi-\zeta)b(e^{r/2}\zeta)$ and Young's inequality with~$1+1/q=1/\ell+1/p$. For~$q=p$ or~$q=2$ this gives
\begin{align}
 \wt{O(r)\dv F}qm
 &\le C_m e^{r/2-r/p}\norm{b^m\nabla G_{a_r}}_\ell\wt Fpm\notag\\
 &\le C_m e^{-r/4}a_r^{-1/2-1/p+1/q}\wt Fpm\,.\label{eq:weightedheat}
\end{align}
In the second line we used~$a_r\le1$ to bound the weighted Gaussian derivative by~$C_m a_r^{-3/2+1/\ell}$. The two time kernels in~\eqref{eq:weightedheat} are integrable, with singularities~$r^{-1/2}$ and~$r^{-3/4}$ at zero.

By~\eqref{eq:oseen},~$bv^G$ is bounded. For the second part of the flux,~$\norm{b^{m+1}G Kf}_p\le\norm{b^{m+1}G}_2\norm{Kf}_4$. Consequently
\begin{equation}\label{eq:weightgain}
 \wt{\Phi f}p{m+1}\le C_m|\alpha|\wt fpm\,.
\end{equation}
Combining~\eqref{eq:weightedheat} and~\eqref{eq:weightgain} first with output~$L_1^p$ and then with output~$L_2^2$ proves
\begin{equation*}
 \X\xrightarrow{\ \A\ } C_0((-\infty,0];L_1^p)
 \xrightarrow{\ \A\ } C_0((-\infty,0];L_2^2)\,.
\end{equation*}
Continuity and vanishing at~$-\infty$ follow by dominated convergence. At the second application the flux belongs to~$L_2^p\subset L^1$, so the spatial integral in~\eqref{eq:oudiv} vanishes after integration in~$\xi$. The mean is continuous on~$L_2^2$, hence it also vanishes after integration in time.

Finally, for~$f\in Z$,
\begin{equation*}
 \wt{\Phi f}p2\le |\alpha|\big(\norm{v^G}_4\wt f22
     +\norm{b^2G}_2\norm{Kf}_4\big)\le C|\alpha|\wt f22\,.
\end{equation*}
The same cancellation and~\eqref{eq:weightedheat} give~\eqref{eq:Pbound}.
\end{proof}

The stability estimate of Gallay and Wayne~\cite{GW} on~$Z$ gives exponential decay for the homogeneous equation. For the forced equation we need a bound uniform in the starting time. We obtain it by propagating the contribution of each time interval up to the observation time.

\begin{lemma}\label{lem:history}
The restriction of~$I+\A$ to~$\Z$ has a bounded inverse.
\end{lemma}

\begin{proof}
Let~$T_\alpha(\sigma)$ be the semigroup generated by the linearized operator~$\LL-\dv\Phi$ studied by Gallay and Wayne~\cite{GW}. By~\eqref{eq:similarityoperators}, the perturbation satisfies
\begin{equation*}
 \dv\Phi f=\alpha\big(v^G\cdot\nabla f+Kf\cdot\nabla G\big)\,.
\end{equation*}
With weight exponent~$m=2$ and decay exponent~$1/4$, the condition~$m>1+2(1/4)$ in their stability estimate holds. For~$f\in Z$ we therefore have
\begin{align}
 T_\alpha(\sigma)f&=O(\sigma)f-\int_0^\sigma P(\sigma-r)T_\alpha(r)f\dd r\,,\label{eq:GWduh}\\
 \norm{T_\alpha(\sigma)f}_Z&\le C_\alpha e^{-\sigma/4}\norm f_Z\,.\label{eq:GWdecay}
\end{align}
For smooth data,~\eqref{eq:GWduh} is the divergence form of the integral formula in~\cite{GW}. The bound~\eqref{eq:Pbound} extends it to~$Z$. Smooth compactly supported functions of integral zero are dense in~$Z$, as is seen by subtracting from each approximant its integral times a fixed test function of integral one.

We solve~$(I+\A)(h+u)=h$ for~$h\in\Z$, equivalently
\begin{equation}\label{eq:u}
 u=-\A(u+h)\,.
\end{equation}
First take~$h$ identically zero on~$(-\infty,\tau_0]$ and set~$u=0$ there. By~\eqref{eq:Pbound} we can choose~$\delta>0$ so that
\begin{equation*}
 \int_0^\delta\norm{P(r)}_{Z\to Z}\dd r\le\frac12\,.
\end{equation*}
Suppose we have solved~\eqref{eq:u} up to~$\beta\ge\tau_0$. The kernel identity~$O(s)P(r)=P(s+r)$ follows from~\eqref{eq:ou}--\eqref{eq:oudiv}, using~$a_s+e^{-s}a_r=a_{s+r}$. Hence
\begin{equation*}
 \int_s^\infty P(r)(u+h)(\beta+s-r)\dd r
 =O(s)\int_0^\infty P(r)(u+h)(\beta-r)\dd r
 =-O(s)u(\beta)\,.
\end{equation*}
All integrals converge in~$Z$ by~\eqref{eq:Pbound}. Thus on~$0\le s\le\min(\delta,-\beta)$ the equation becomes
\begin{equation}\label{eq:segment}
 u(\beta+s)=O(s)u(\beta)-\int_0^s P(s-r)(u+h)(\beta+r)\dd r\,.
\end{equation}
The right side is a contraction on the space of continuous~$Z$-valued functions on this interval. By~\eqref{eq:GWduh} its solution is
\begin{equation*}
 u(\beta+s)=T_\alpha(s)u(\beta)+b_\beta(s)\,,\quad
 \sup_s\norm{b_\beta(s)}_Z\le\norm h_{\Z}\,,
\end{equation*}
where~$b_\beta$ solves~\eqref{eq:segment} with zero initial value. The bound follows by absorbing half the supremum norm of~$b_\beta$.

Fix~$\tau\in(\tau_0,0]$ and partition~$[\tau_0,\tau]$ at points~$\beta_0=\tau_0<\dots<\beta_N=\tau$, taking all intervals of length~$\delta$ except possibly the first, which can be shorter. By uniqueness on each short interval the solution is independent of the partition. The semigroup law gives
\begin{equation*}
 u(\tau)=\sum_{i=0}^{N-1}T_\alpha(\tau-\beta_{i+1})
                    b_{\beta_i}(\beta_{i+1}-\beta_i)\,.
\end{equation*}
Each contribution is propagated by one semigroup operator. Applying~\eqref{eq:GWdecay} only after this composition yields
\begin{equation*}
 \norm u_{\Z}\le C_\alpha\sum_{j=0}^\infty e^{-j\delta/4}\norm h_{\Z}\,.
\end{equation*}
The bound is independent of~$\tau_0$. Continuous cutoffs at large negative times approximate any~$h\in\Z$ in norm. Thus~$h\mapsto h+u$ extends to a bounded right inverse, since~$\A$ is bounded on~$\Z$ by~\eqref{eq:Pbound}.

If~$w=-\A w$ in~$\Z$, the same splitting at any~$\beta<\tau$ gives~$w(\tau)=T_\alpha(\tau-\beta)w(\beta)$ by local uniqueness. Letting~$\beta\to-\infty$ in~\eqref{eq:GWdecay} proves injectivity.
\end{proof}

\begin{proof}[Proof of Proposition~\ref{prop:inverse}]
Let~$R_Z$ be the inverse on~$\Z$ given by Lemma~\ref{lem:history}. By Lemma~\ref{lem:gain},
\begin{equation}\label{eq:inverseformula}
 \mathcal R=I-\A+R_Z\A^2
\end{equation}
is bounded on~$\X$. Left multiplication by~$I+\A$ gives~$I-\A^2+\A^2=I$. For the other order, use~$\A^2(I+\A)=(I+\A)|_{\Z}\A^2$. Thus~$\mathcal R$ is a two-sided inverse. The operator~$\A$ depends linearly on~$\alpha$ on a fixed space, so continuity of inversion gives a uniform bound on~$[-M,M]$. The similarity isometry removes the dependence on~$T$ and~$z$. Finally~\eqref{eq:bilinear} gives the first bound in~\eqref{eq:inversebound}, and~$R_{\alpha,z}-I=-A_{\alpha,z}R_{\alpha,z}$ gives the last.
\end{proof}

For comparison, let~$\Sigma_{\alpha,z}(t,s)$ denote the whole-plane evolution linearized about~$g$ in~\eqref{eq:oseen}. Suppose that~$h\in X_T^0$ is smooth, has compact spatial support and vanishes near time zero. Then~$w=R_{\alpha,z}h-h$ satisfies~$w=-\D L_g(w+h)$. Variation of constants and uniqueness at positive times give
\begin{equation*}
 (R_{\alpha,z}h)(t)-h(t)=-\int_0^t\Sigma_{\alpha,z}(t,s)\dv\big((L_g h)(s)\big)\dd s\,.
\end{equation*}
The derivative estimate of Dalibard and Gallay~\cite{DG}, applied to each component of~$(L_g h)(s)$, introduces a factor~$(t/s)^\kappa$ in~\eqref{eq:beta}. The integral~$\mathrm B(1/2-\kappa,1/q-1/2)$ is finite for~$0<\kappa<1/2$ and~$q=1,p$. Together with~\eqref{eq:bilinear}, this bound extends the formula to~$X_T^0$ by density. For data prescribed at time~$s$, the same factor may dominate the decay of the~$L^1$ norm as~$s\downarrow0$. In Lemma~\ref{lem:history} we use~\eqref{eq:GWdecay} on~$Z$ to estimate the integral over the past.

\subsection{Localization and interactions between vortices}\label{sec:local}

We first compare the Stokes and heat integrals near one vortex and then estimate the interaction between two distinct vortices. We apply spatial cutoffs to the fluxes and to the outputs of the integral operators. This avoids derivatives of the cutoffs and allows us to work on~$X_T^0$ before imposing the wall condition.

For~$g,V$ as in~\eqref{eq:oseen}, let~$B_z(d)=B(z,d)$ and put
\begin{equation*}
 \varepsilon_d(T)=T^{1/4}d^{-1/2}+e^{-c d^2/T}\,,\quad d>0\,,
\end{equation*}
where~$c>0$ is a sufficiently small numerical constant. The explicit formula gives
\begin{equation*}
 \norm{\ind_{B_z(d)^c} V(t)}_4\le C|\alpha|d^{-1/2}\,,\quad
 t^{1/4}\norm{\ind_{B_z(d)^c} g(t)}_p\le C|\alpha| e^{-c d^2/t}\,.
\end{equation*}
Estimating the two products in~$L_gh$ by H\"older's inequality yields
\begin{equation}\label{eq:fluxlocal}
 \yt{\ind_{B_z(d)^c}L_g h}\le C|\alpha|\varepsilon_d(T)\xt h\,.
\end{equation}
This estimate only uses~$\xt h$, even in the term involving the nonlocal field~$Kh$.

\begin{lemma}\label{lem:wall}
For each fixed~$z\in H$,
\begin{equation}\label{eq:wall}
 \norm{(\D_H-\D)L_g}_{X_T\to X_T}\longrightarrow0\quad (T\downarrow0)\,.
\end{equation}
For all~$z\in H$ and~$T>0$ this norm is at most~$C|\alpha|$. Both assertions also hold with the output measured in~$\sup_{0<t\le T}\norm{\cdot}_1$.
\end{lemma}

\begin{proof}
Let~$d=z_2/2$. The part of~$L_g h$ outside~$B_z(d)$ is controlled by~\eqref{eq:fluxlocal} and~\eqref{eq:bilinear}. For the remaining flux~$F$ one has~$y_2\ge d$ on the support. In the upper half-plane the difference has kernel~$-\nabla_y\K_2$. Its~$L^1$ and~$L^p$ norms in~$x$ at time~$b>0$ are at most~$C/d$ and~$Cd^{-5/4}b^{-1/8}$ by~\eqref{eq:K2}. Thus
\begin{align*}
 \norm{J(\D_H-\D)F(t)}_1&\le C d^{-1}\sqrt t\,\yt F\,,\\
 t^{1/4}\norm{J(\D_H-\D)F(t)}_p
 &\le C d^{-5/4}t^{1/4}\int_0^t(t-s)^{-1/8}s^{-1/2}\dd s\,\yt F\\
 &\le C d^{-5/4}t^{5/8}\yt F\,.
\end{align*}
In the lower half-plane only the free heat term remains. For~$q=1,p$ the~$L^q$ norm of its derivative kernel there is at most~$Cb^{-3/2+1/q}e^{-cd^2/b}$. This gains a factor~$e^{-cd^2/T}$ in~\eqref{eq:beta}. Since~${\yt F\le C|\alpha|\xt h}$, the claimed convergence follows. The uniform bound follows directly from~\eqref{eq:bilinear}.
\end{proof}

For the single atom with atomless remainder in~\eqref{eq:mixedw}, we have now proved
\begin{equation*}
 I+\D_H L_{o+b}=I+A_{\alpha,z}+(\D_H-\D)L_g+\D_H L_{o-g+b}\,.
\end{equation*}
On~$X_T^0$, the last two summands tend to zero in operator norm. Proposition~\ref{prop:inverse} and a Neumann series give an inverse bounded independently of small~$T$. The fixed point argument following~\eqref{eq:fixed} therefore applies directly to~\eqref{eq:mixedw}. For general data we work directly with the Stokes approximation~$S(t)\mu$. This construction is independent of the nonlinear single-vortex solution.

For a family of atoms we write
\begin{equation*}
 g_j(t)=\alpha_jG_t(\cdot-z_j)\,,\quad V_j=K g_j\,,\quad
 A_j=\D L_{g_j}\,,\quad R_j=(I+A_j)^{-1}\,.
\end{equation*}
For the product~$A_iA_j$ we need convergence uniform over the unit ball of~$X_T^0$. In particular, the input may depend on~$T$.

\begin{lemma}\label{lem:cross}
For fixed~$z_i\ne z_j$,
\begin{equation}\label{eq:cross}
 \norm{A_i A_j}_{X_T^0\to X_T^0}\longrightarrow0\quad (T\downarrow0)\,,\quad
 \norm{A_i A_j}_{X_T^0\to X_T^0}\le C|\alpha_i\alpha_j|\,.
\end{equation}
\end{lemma}

\begin{proof}
Set~$d=|z_i-z_j|/4$ and~$B_k=B(z_k,d)$ for~$k=i,j$. For~$\xt h\le1$, denote the function~$A_jh$ by~$q$ throughout this proof. By~\eqref{eq:bilinear},
\begin{equation}\label{eq:qbound}
 \norm{q(t)}_1+t^{1/4}\norm{q(t)}_p\le C|\alpha_j|\,.
\end{equation}
We claim that the output also satisfies
\begin{equation}\label{eq:qfar}
 \xt{\ind_{B_j^c}q}\le C|\alpha_j|\varepsilon_{d/2}(T)\,.
\end{equation}
For the part of~$L_{g_j}h$ outside~$B(z_j,d/2)$ use~\eqref{eq:fluxlocal}. The complementary part reaches~$B_j^c$ through the derivative heat kernel restricted to distances at least~$d/2$. Its~$L^p$ norm is bounded by~${C(t-s)^{-3/4}\exp(-cd^2/(t-s))}$, which proves~\eqref{eq:qfar} using~\eqref{eq:beta}.

Write~$q_{\rm in}=\ind_{B_j}q$ and~$q_{\rm out}=q-q_{\rm in}$. The contribution of~$q_{\rm out}$ to~$L_{g_i}q$ is bounded in~$Y_T$ by~$C|\alpha_i\alpha_j|\varepsilon_{d/2}(T)$. For the other part we have
\begin{equation*}
 \norm{V_i q_{\rm in}}_1\le C|\alpha_i|d^{-1}\norm{q_{\rm in}}_1\,,\quad
 \sup_{B_i}|K q_{\rm in}|\le C d^{-1}\norm{q_{\rm in}}_1\,.
\end{equation*}
The second bound uses the distance between~$B_i$ and~$B_j$. It controls~$g_i K q_{\rm in}$ on~$B_i$ by~\eqref{eq:qbound}. Outside~$B_i$ use the Gaussian tail of~$g_i$ and~$\norm{K q_{\rm in}}_4\le C\norm{q_{\rm in}}_p$. Thus
\begin{equation*}
 \yt{L_{g_i}q}\le C|\alpha_i\alpha_j|
 \Big(\varepsilon_{d/2}(T)+\frac{\sqrt T}{d}\Big)\,.
\end{equation*}
Applying~$\D$ proves convergence. Multiplying the two bounds for~$A_i,A_j$ in~\eqref{eq:inversebound} gives the estimate independent of the separation.
\end{proof}

We now combine the local inverses for general measure data.

Let~$\mu\in\M(H)$ have total variation at most~$M$ and denote its atoms as in Lemma~\ref{lem:linear}. The sum~$g_*=\sum_jg_j$ converges absolutely in~$X_T$ since~$\sum_j|\alpha_j|\le M$. In particular,
\begin{equation}\label{eq:remainder}
 a_\mu=g_*+e\,,\quad e\in X_T^0\,,\quad
 \xt{a_\mu}+\sum_j\xt{g_j}\le CM\,.
\end{equation}
By~\eqref{eq:atoms}, the critical norm of~$e$ tends to zero as~$T\downarrow0$, whereas the wall layer may have a nonzero limiting~$L^1$ norm.

\begin{proposition}\label{prop:multi}
For~$0<T\le T_0(\mu)$ the operator
\begin{equation}\label{eq:linearoperator}
 \mathcal P_\mu=I+\D_H L_{a_\mu}
\end{equation}
has a bounded two-sided inverse on~$X_T^0$. Its inverse norm is bounded by a constant~$L(M)$ depending only on~$M$.
\end{proposition}

\begin{proof}
All operator norms below are taken on~$X_T^0$. By~\eqref{eq:remainder},
\begin{equation}\label{eq:multidecomp}
 \mathcal P_\mu=Q+\mathcal E\,,\quad
 Q=I+\sum_j A_j\,,\quad
 \mathcal E=\D_H L_e+\sum_j(\D_H-\D)L_{g_j}\,.
\end{equation}
The first error is bounded by~$C\xt e\to0$ as~$T\downarrow0$. Each summand in the second tends to zero by Lemma~\ref{lem:wall} and is bounded by~$C|\alpha_j|$. Hence~$\norm{\mathcal E}\to0$.

Define
\begin{equation}\label{eq:parametrix}
 P=I+\sum_j(R_j-I)=I-\sum_j A_jR_j\,.
\end{equation}
This series converges absolutely in operator norm, with~$\norm P\le1+CC_M M=:K_M$ by Proposition~\ref{prop:inverse}. The identities~$R_j-I=-A_jR_j=-R_jA_j$ cancel all terms involving just one centre in both products,
\begin{equation}\label{eq:LR}
 QP=I-\sum_{i\ne j}A_i A_j R_j\,,\quad
 PQ=I-\sum_{i\ne j}R_j A_j A_i\,.
\end{equation}
The order of the factors places the two distinct vortex operators next to one another in each sum. Lemma~\ref{lem:cross} applies to each ordered pair, and~$CC_M|\alpha_i\alpha_j|$ is a summable majorant. Both products thus tend to the identity.

Choose~$\eta>0$ so that~$CK_M\eta+2CC_M M\eta<1/4$. Since~$\sum_j|\alpha_j|<\infty$, we can retain a finite set of indices for which the sum of the omitted absolute circulations is at most~$\eta$. The omitted part of~$\mathcal E$ in~\eqref{eq:multidecomp} has norm at most~$C\eta$. In each sum in~\eqref{eq:LR}, the terms with at least one omitted index contribute at most~$2CC_M M\eta$. We now choose~$T_0(\mu)$ using the heights and mutual distances of the retained centres and the decay of~$\xt e$. For all~$T\le T_0(\mu)$ we can ensure
\begin{equation*}
 \norm{\mathcal P_\mu P-I}\le\frac12\,,\quad
 \norm{P\mathcal P_\mu-I}\le\frac12\,.
\end{equation*}
The first inequality gives a right inverse and the second a left inverse, which coincide. We may take~$L(M)=2K_M$. The construction also includes the empty family of atoms, when~$P=Q=I$.
\end{proof}

\section{Global well-posedness and dependence on the data}\label{sec:wellposedness}

We construct the solution near time zero using the inverse in Proposition~\ref{prop:multi}. After continuation, the estimates from a positive time will allow us to recover the interior trace from convergence along a sequence of times tending to zero.

\subsection{Local construction}\label{sec:construct}

Substituting~\eqref{eq:remainderintro} into~\eqref{eq:integral} gives the operator~$\mathcal P_\mu$ in~\eqref{eq:linearoperator}. Proposition~\ref{prop:multi} bounds its inverse on~$X_T^0$. We next show that the error~$\D_H B(a_\mu,a_\mu)$ belongs to~$X_T^0$ and tends to zero in~$L^1$ as~$t\downarrow0$.

For each~$j$, the field~$V_j$ is divergence free and tangent to the level circles of~$g_j$. Hence~$\dv(V_jg_j)=0$. The same cancellation survives our restriction of fluxes to~$H$,
\begin{equation}\label{eq:self}
 S(b)\dv J(V_j(s)g_j(s))=0\quad (b,s>0)\,.
\end{equation}
Indeed, integration by parts in~\eqref{eq:source} has no wall term because~$\K(x,y,b)$ vanishes at~$y_2=0$. Decay of the Gaussian removes the term at infinity. One may first integrate on~$y_2>\varepsilon$ and then pass to the limit by dominated convergence, using~\eqref{eq:kernelpoint} at fixed~$b$ after rescaling.

\begin{lemma}\label{lem:forcing}
For every~$T>0$ the flux
\begin{equation}\label{eq:selfsubtract}
 F_\mu=B(a_\mu,a_\mu)-\sum_j V_jg_j
\end{equation}
belongs to~$Y_T^0$. In particular,
\begin{equation}\label{eq:fmu}
 f_\mu=-\D_H B(a_\mu,a_\mu)=-\D_H F_\mu\in X_T^0\,,\quad
 \norm{f_\mu(t)}_1\longrightarrow0\,.
\end{equation}
\end{lemma}

\begin{proof}
The products in the expansion of~$B(g_*,g_*)$ are absolutely summable in~$Y_T$ by~\eqref{eq:bilinear}. Every term involving~$e$ in~\eqref{eq:remainder} belongs to~$Y_T^0$. For~$i\ne j$ take~$d=|z_i-z_j|/4$. The bound~$|V_i|\le C|\alpha_i|/d$ inside~$B(z_j,d)$ and the Gaussian tail of~$g_j$ outside give
\begin{equation*}
 \sqrt t\,\norm{V_i(t)g_j(t)}_1
 \le C|\alpha_i\alpha_j|\Big(\frac{\sqrt t}{d}+e^{-cd^2/t}\Big)\longrightarrow0\,.
\end{equation*}
Since~$Y_T^0$ is closed in~$Y_T$, the sum of~$V_i g_j$ over~$i\ne j$ belongs to~$Y_T^0$. Thus~$F_\mu\in Y_T^0$ by~\eqref{eq:selfsubtract}. Equations~\eqref{eq:self} and~\eqref{eq:vanish} give~\eqref{eq:fmu}.
\end{proof}

Let~$C_B\ge1$ bound the bilinear operator~$\D_H B$ in~\eqref{eq:bilinear}, with both output norms included. Fix~$\mu$, take~$M\ge\tv\mu$ and restrict to~$T\le T_0(\mu)$. In~$X_T^0$ the equation becomes
\begin{equation}\label{eq:fixed}
 w=\mathcal P_\mu^{-1}\big(f_\mu-\D_H B(w,w)\big)\,.
\end{equation}
As~$\xt{f_\mu}\to0$, we can decrease~$T$ until~$4 C_B L(M)^2\xt{f_\mu}\le1/2$. The right side of~\eqref{eq:fixed} then maps the closed ball of radius~$2L(M)\xt{f_\mu}$ into itself and has Lipschitz constant at most~$1/2$ there. If the radius is zero, take~$w=0$. In all cases the resulting~$W=a_\mu+w$ satisfies~\eqref{eq:integral}, and Lemma~\ref{lem:integral} gives a mild solution~$\omega=JW$.

To recover the~$L^1$ estimate, return to the equation before inversion. We have
\begin{equation}\label{eq:starflux}
 w=-\D_H F\,,\quad F=B(W,W)-\sum_j V_jg_j=F_\mu+L_{a_\mu}w+B(w,w)\in Y_T^0\,.
\end{equation}
By~\eqref{eq:vanish} this yields
\begin{equation}\label{eq:short}
 \norm{w(t)}_1+t^{1/4}\norm{w(t)}_p\longrightarrow0\,.
\end{equation}
Thus the~$L^1$ approximation follows from the flux identity~\eqref{eq:starflux}, with the inverse acting only on~$X_T^0$.

We extend~\eqref{eq:short} to all scale-invariant Lebesgue norms. For a related smoothing argument, see Dalibard and Gallay~\cite{DG}. Near~$s=0$ we use the cancellation in~\eqref{eq:starflux}. Near~$s=t$ we use the~$L^3$ bound on the flux derived below.

\begin{proposition}\label{prop:endpoint}
For the local solution just constructed,
\begin{equation}\label{eq:allq}
 \lim_{t\downarrow0}t^{1-1/q}\norm{\omega(t)-S(t)\mu}_q=0
 \quad (1\le q\le\infty)\,.
\end{equation}
\end{proposition}

\begin{proof}
For~$1\le q<2$, the bound~$\norm{B(W,W)(s)}_1\le Cs^{-1/2}$ from~\eqref{eq:bilinear} gives~${\norm{\omega(t)}_q\le C_qt^{-1+1/q}}$ by~\eqref{eq:integral},~\eqref{eq:basebounds} and~\eqref{eq:beta}. Taking~$q=12/7$ and using~\eqref{eq:hls}, we obtain
\begin{equation*}
 \norm{\omega(s)}_{12/7}\le C s^{-5/12}\,,\quad
 \norm{u(s)}_{12}\le C s^{-5/12}\,,\quad
 \norm{u(s)\omega(s)}_{3/2}\le C s^{-5/6}\,.
\end{equation*}
With~$(r,q)=(3/2,3)$ in~\eqref{eq:smoothing} we obtain
\begin{equation*}
 \norm{\omega(t)}_3\le Ct^{-2/3}
       +C\int_0^t(t-s)^{-5/6}s^{-5/6}\dd s\le C't^{-2/3}\,.
\end{equation*}
Split the Biot--Savart integral at radius~$\sqrt t$. The near kernel has~$L^{3/2}$ norm at most~$Ct^{1/6}$, so by~\eqref{eq:compatible}
\begin{equation*}
 \norm{u(t)}_\infty\le C\big(t^{1/6}\norm{\omega(t)}_3
                           +t^{-1/2}\norm{\omega(t)}_1\big)\le Ct^{-1/2}\,.
\end{equation*}
It follows that~$\norm{F(s)}_3\le Cs^{-7/6}$ for the flux in~\eqref{eq:starflux}. Indeed the same bound for the subtracted sum follows from~$\norm{V_j(s)}_\infty\norm{g_j(s)}_3\le C|\alpha_j|^2s^{-7/6}$ and~$\sum_j|\alpha_j|^2<\infty$.

Fix~$0<\delta<1/2$. For~$s<(1-\delta)t$ apply the~$L^1$ to~$L^\infty$ bound to~$F(s)$. On the remaining interval apply~\eqref{eq:smoothing} from~$L^3$ to~$L^\infty$. This gives
\begin{align*}
 t\norm{w(t)}_\infty
 &\le Ct(\delta t)^{-3/2}\int_0^{(1-\delta)t}s^{-1/2}\dd s\,\norm F_{Y_t}
      +Ct\int_{(1-\delta)t}^t(t-s)^{-5/6}s^{-7/6}\dd s\\
 &\le C\delta^{-3/2}\norm F_{Y_t}+C\delta^{1/6}\,.
\end{align*}
These bounds can be applied to the integral already defined in~$L^1$ by pairing with smooth compactly supported test functions and using duality. This avoids any strong measurability assumption in~$L^\infty$. First let~$t\downarrow0$ using~$F\in Y_T^0$, then let~$\delta\downarrow0$. Interpolation with~\eqref{eq:short} proves~\eqref{eq:allq}.
\end{proof}

\subsection{Initial traces and global continuation}\label{sec:global}

We use the~$L^1$ approximation in~\eqref{eq:short} to identify the wall measure. At any positive time the vorticity is an integrable function in~$L^1_\perp(H)$, so the solution can be continued by the theory of Abe~\cite{Abe}.

Combining~\eqref{eq:layer} with~\eqref{eq:short} gives an expansion in~$L^1(H)$,
\begin{equation}\label{eq:wallprofile}
 \omega(t)=J(G_t*E\mu)-2\ga_t(x_2)\gamma[\mu](x_1)+o_{L^1}(1)\,.
\end{equation}
For fixed~$y\in H$ the Gaussian centred at~$y$ and restricted to~$H$, tested against every~$\psi\in C_0(\overline H)$, converges to~$\psi(y)$. Dominated convergence applies in~$y$. The measures~$2\ga_t(x_2)\dd x_2$ on the positive half-line have mass one and converge on its closure to the point mass at zero. Thus
\begin{equation}\label{eq:closedtrace}
 \lim_{t\downarrow0}\int_H\psi(x)\omega(t,x)\dd x
 =\int_H\psi\dd\mu-\int_\R\psi(x_1,0)\gamma[\mu](x_1)\dd x_1\,.
\end{equation}
Extending a test function in~$C_0(H)$ by zero on the boundary gives the desired interior trace. At each positive time~$\int_H\omega(t)=\int_\R\gamma[\omega(t)]=0$. The wall term has signed mass~$-\mu(H)$ by~$\int_\R P_h=1$, accounting for the difference between the positive-time mass and the interior trace.

The velocity converges weak-star to~$K_H\mu$ in~$L^{2,\infty}(H)$. In fact, its norm in that space is bounded by~$C\norm{\omega(t)}_1$. For~$\zeta\in C_c^\infty(H)^2$ the function
\begin{equation*}
 y\longmapsto \int_H \big(k(x-y)-k(x-y^*)\big)\cdot\zeta(x)\dd x
\end{equation*}
belongs to~$C_0(H)$ by local integrability and decay of~$k$ and cancellation on the wall. Fubini's theorem gives the claim for these tests. Density in~$L^{2,1}(H)^2$ then gives the stated convergence.

\begin{proof}[Proof of Corollary~\ref{cor:limits}]
The upper bound in~\eqref{eq:masslimit} follows from~\eqref{eq:wallprofile}. The lower bound follows by weak-star lower semicontinuity in~\eqref{eq:closedtrace}, since~$\mu$ and the wall measure are mutually singular. For~$q>1$,~\eqref{eq:atoms} and~\eqref{eq:allq} reduce the limit to that of the sum of whole-plane Gaussians. For a finite family, truncate each Gaussian to a fixed ball about its centre, choosing the balls disjoint. The discarded parts are exponentially small in the scaled norm. On the disjoint balls one takes the~$\ell^q$ norm of the individual norms, or the maximum for~$q=\infty$. The scaled norm of any omitted tail is bounded by~$\norm{G_1}_q$ times the sum of its absolute circulations, proving the result for countable families.
\end{proof}

To restart the solution with data in~$L^1_\perp(H)\cap L^p(H)$, we identify the vorticity integral in~\eqref{eq:mild} with the curl of the velocity integral in the formulation of Abe~\cite{Abe}. Let~$S_v$ denote the no-slip Stokes semigroup on velocities and~$\PP$ the Helmholtz projection in~$H$.

\begin{lemma}\label{lem:restart}
For~$f\in L^1_\perp(H)\cap L^p(H)$ there is a global mild solution with initial vorticity~$f$ satisfying
\begin{equation}\label{eq:restart}
 \widetilde\omega(h)=S(h)f-\int_0^h S(h-s)\dv(\widetilde u\widetilde\omega)(s)\dd s\,,
 \quad \widetilde u=K_H\widetilde\omega\,.
\end{equation}
It satisfies~$\norm{\widetilde\omega(h)-f}_1+h^{1/4}\norm{\widetilde\omega(h)}_p\to0$ as~$h\downarrow0$, and its velocity solves the no-slip Navier--Stokes equations.
\end{lemma}

\begin{proof}
The measure~$f\dd x$ has no atoms. By~\eqref{eq:hls} and the weak Young inequality,~$K_Hf\in L^4\cap L^{2,\infty}$, and it is solenoidal with zero normal and tangential traces. Thus the results of Abe~\cite{Abe} give a solution on every finite time interval with the indicated limits and the velocity equation. We check the agreement of the integrals.

The vorticity operator in~\cite{Abe} is~$\curl S_v(t)K_H$. It equals~$S(t)$, as one can verify by integrating by parts in~\eqref{eq:poissonkernel} with~$s=z_2$. In fact, writing~$E_0(x)=-(2\pi)^{-1}\log|x|$, we have~$\partial_hP_h=2\partial_1^2E_0(\cdot,h)$, and hence
\begin{align*}
 \K(x,y,t)={}&G_t(x-y)+G_t(x-y^*)\\
 &+4\int_0^{y_2}\!\int_\R G_t(x-z^*)\partial_1^2 E_0(y-z)\dd z_1\dd z_2
      -2\ga_t(x_2)(\ga_t*P_{y_2})(x_1-y_1)\,.
\end{align*}
This is precisely the kernel in~\cite{Abe}. The upper endpoint uses~$P_0=\delta_0$. The double integral can be taken first in~$z_1$, moving both horizontal derivatives onto the Gaussian before passing to the upper endpoint.

For~$F\in C_c^\infty(H)^2$ we have~$\PP F^\perp=K_H[\dv F]$. Both fields are solenoidal with curl~$\dv F$ and zero normal trace. The first field belongs to~$L^2$ by boundedness of the orthogonal projection. The second is locally bounded up to the wall and decays quadratically at infinity by the image cancellation for compactly supported data. Their difference extends by even reflection in the tangential component and odd reflection in the normal component to a curl-free, divergence-free~$L^2$ field in the plane, which vanishes. It follows that
\begin{equation}\label{eq:velsource}
 \curl S_v(b)\PP F^\perp=S(b)\dv F\quad (b>0)\,.
\end{equation}
By~\cite{Abe}, the composite map~$F\mapsto\curl S_v(b)\PP F^\perp$ extends from smooth compactly supported fields to~$L^1(H)^2$ with values in~$L^1(H)$ and norm at most~$Cb^{-1/2}$. By~\eqref{eq:basebounds} and density,~\eqref{eq:velsource} holds for every integrable flux.

The solution constructed by Abe~\cite{Abe} satisfies~$\norm{\widetilde u(s)\widetilde\omega(s)}_1\le C s^{-1/2}$ on finite intervals by its scaled~$L^4$ and~$L^p$ bounds. Thus~\eqref{eq:velsource} applies inside the time integral. Abe uses~${\nabla^\perp=(\partial_2,-\partial_1)}$, so~${\nabla^\perp\cdot=-\curl}$. The vorticity formula in that convention gives~\eqref{eq:restart}. Positive-time continuity of~$\widetilde u$ in~$L^4$ and~$\widetilde\omega$ in~$L^p$ gives~$E(\widetilde u\widetilde\omega)\in Y_T$ on every finite interval. By the continuity argument following~\eqref{eq:beta} and the range of~\eqref{eq:source},~\eqref{eq:restart} is continuous at positive times in~$L^1_\perp\cap L^p$. Splitting it using~\eqref{eq:combine} proves~\eqref{eq:mild}.
\end{proof}

\begin{proof}[Proof of existence in Theorem~\ref{thm:main}\textup{(i)} and proof of \textup{(ii)}]
Choose any~$t_*$ strictly inside the local existence interval and apply Lemma~\ref{lem:restart} with~$f=\omega(t_*)$. In relative time~$h=t-t_*$ the original solution also satisfies~\eqref{eq:restart}. Both solutions have~$h^{1/4}\norm{\cdot}_p$ tending to zero, the original one by continuity at~$t_*$. Subtract the two equations. By~\eqref{eq:bilinear}, the~$X_\delta$ norm of the zero-extended difference is bounded by itself times~$C_B$ times the sum of the two relative~$X_\delta$ norms. This factor is less than one for small~$\delta$. The solutions coincide on the entire overlap, since an interior endpoint of agreement would allow the same argument starting there.

We can therefore continue the local solution globally. Splitting at~$t_*$ and applying~\eqref{eq:combine} gives~\eqref{eq:mild} across the join. For each positive time we can restart at an earlier positive time and apply Lemma~\ref{lem:restart}. The velocity of the continued solution thus satisfies~\eqref{eq:NS}. The finite-time bounds follow from~\eqref{eq:allq},~\eqref{eq:basebounds} and the bounds of the restarted solution on compact positive-time intervals. The initial traces follow from~\eqref{eq:closedtrace} and the velocity convergence proved immediately afterwards.
\end{proof}

\subsection{Uniform estimates from a positive time}\label{sec:uniform}

We now bound the solution at time~$t$ in terms of the vorticity at a single earlier time~$a$. The bound will be independent of~$t-a$. This independence is needed both at large times and when the initial trace is known only along a sequence.

\begin{proposition}\label{prop:uniform}
Let~$\omega$ be any mild solution in the sense of Definition~\ref{def:mild}. If~$a<t$ belong to its interval of definition and~$m=1+\norm{\omega(a)}_1$, then
\begin{equation}\label{eq:restartbound}
 \norm{\omega(t)}_1+(t-a)\norm{\omega(t)}_\infty+
 \sqrt{t-a}\,\norm{u(t)}_\infty+\norm{u(t)}_{2,\infty}\le C(m)\,.
\end{equation}
\end{proposition}

Write~$L^2_\sigma$ for the closure of compactly supported smooth solenoidal fields in~$L^2(H)^2$. Let~$A$ be the nonnegative self-adjoint Dirichlet Stokes operator on~$L^2_\sigma$. Its form domain is~$V=H^1_0(H)^2\cap L^2_\sigma$, with~$\norm{A^{1/2}z}_2=\norm{\nabla z}_2$. We use~$S_v(r)=e^{-rA}$ and its consistent extensions to the solenoidal~$L^q$ spaces. For~$1<q\le b<\infty$ the velocity estimates of~\cite{Abe} give
\begin{align}
 \norm{S_v(r)z}_b+\sqrt r\,\norm{\nabla S_v(r)z}_b
 &\le C_{q,b}r^{-1/q+1/b}\norm z_q\,,\label{eq:vsmooth}\\
 \norm{S_v(r)\PP\dv Q}_q&\le C_q r^{-1/2}\norm Q_q\,.\label{eq:vdiv}
\end{align}
Here~$z$ is solenoidal with zero normal trace and~$(\dv Q)_i=\sum_j\partial_j Q_{ij}$. We also need
\begin{equation}\label{eq:gradend}
 \norm{\nabla S_v(r)z}_\infty\le Cr^{-1}\norm z_2\quad(z\in L^2_\sigma)\,.
\end{equation}
Indeed,~\eqref{eq:velsource} and~\eqref{eq:smoothing} with input in~$L^2$ give~$\norm{\curl S_v(r)z}_\infty\le Cr^{-1}\norm z_2$ by approximation of~$z$ by smooth fields~$F^\perp$. Horizontal translations preserve the Stokes form, so horizontal differentiation commutes with~$S_v$. By splitting the time in half and using~\eqref{eq:vsmooth},
\begin{equation*}
 \norm{\partial_1 S_v(r)z}_4\le Cr^{-3/4}\norm z_2\,,\quad
 \norm{\nabla\partial_1 S_v(r)z}_4\le Cr^{-5/4}\norm z_2\,.
\end{equation*}
The inequality~$\norm g_\infty\le C\norm g_4^{1/2}\norm{\nabla g}_4^{1/2}$ bounds the tangential derivative in~$L^\infty$. The divergence and the curl then determine both normal derivatives.

For the proof of Proposition~\ref{prop:uniform}, translate~$a$ to zero and put~$f=\omega(0)$. We first take~$a$ in the interior of the original interval. All constants denoted by~$C_m$ may be chosen nondecreasing in~$m=1+\norm f_1$. Put
\begin{equation}\label{eq:vh}
 v(s)=S_v(s)K_H f=K_H S(s)f\,,\quad h(s)=u(s)-v(s)\,,\quad
 Q=u\otimes u\,,\quad F=u\omega\,.
\end{equation}
The identity for~$v$ follows from the curl formula in Lemma~\ref{lem:restart} and uniqueness of an~$L^4$ field with prescribed curl, divergence and normal trace. In fact the difference of two such fields extends by even reflection of the first component and odd reflection of the second to a harmonic field in~$\R^2$. The same argument works in~$L^2+L^4$, since the mean value of such a field on a ball tends to zero as the radius tends to infinity.

On every compact time interval starting at this new origin,~$\omega$ is bounded in~$L^1\cap L^2\cap L^3$ and~$u$ in~$L^4\cap L^\infty$. To see this, restart slightly earlier. Continuity in~$L^p$ bounds the relative critical norm. The estimates in the proof of Proposition~\ref{prop:endpoint} give successively the~$L^{12/7}$ and~$L^3$ bounds on the vorticity and the~$L^\infty$ bound on the velocity. These preliminary bounds may depend on the interval and on the solution.

In particular~$F$ is bounded there in~$L^1\cap L^2$. We have
\begin{equation}\label{eq:hduh}
 h(s)=-\int_0^s S_v(s-\sigma)\PP F(\sigma)^\perp\dd\sigma
     =-\int_0^s S_v(s-\sigma)\PP\dv Q(\sigma)\dd\sigma\,.
\end{equation}
To compute the curl of the first integral, fix~$0<\sigma<s$ and put~$r=s-\sigma$. Choose~$F_j\in C_c^\infty(H)^2$ converging to~$F(\sigma)$ in both~$L^1$ and~$L^2$. By~\eqref{eq:basebounds},~$S(r)\dv F_j$ converges in~$L^1$, while~$S_v(r)\PP F_j^\perp$ converges in~$L^2$. Taking distributional limits in~\eqref{eq:velsource} identifies~$S(r)\dv F(\sigma)$ as the curl of~$S_v(r)\PP F(\sigma)^\perp$. Moreover, by~\eqref{eq:vsmooth} and~\eqref{eq:basebounds},
\begin{equation*}
 \norm{\nabla S_v(r)\PP F(\sigma)^\perp}_2+\norm{S(r)\dv F(\sigma)}_1
 \le Cr^{-1/2}\big(\norm{F(\sigma)}_2+\norm{F(\sigma)}_1\big)\,.
\end{equation*}
The singularity at~$\sigma=s$ is integrable. Thus the first integral in~\eqref{eq:hduh} belongs to~$V$. By~\eqref{eq:mild} its curl is~${\omega(s)-S(s)f}$. Reflection gives the first equality.

The second equality follows from~$\dv Q=F^\perp+\nabla(|u|^2/2)$. By the Calder\'on--Zygmund estimate for the odd extension,~$\nabla u\in L^2$ at positive times. Thus~$|u|^2/2\in H^1$ since~$u\in L^4\cap L^\infty$, and the projection annihilates its gradient. Since~$Q$ is locally bounded in time in~$L^2$, the Stokes form gives~$h\in C([0,b];L^2_\sigma)\cap L^2(0,b;V)$ and~$\partial_s h\in L^2(0,b;V')$ on each such interval. In particular~${h(0)=0}$. Taking the curl also gives the vorticity equation in the interior.

Write~$Y(s)=\norm{h(s)}_2^2$ and~$D(s)=\norm{\nabla h(s)}_2^2$. Testing with~$h$ gives
\begin{equation*}
 \frac12Y'+D=\int_H Q:\nabla h
 \le \big(\norm v_4^2+\norm v_4\norm h_4\big)D^{1/2}\,.
\end{equation*}
Indeed,~$\int_H(u\cdot\nabla)h\cdot h=0$ by approximation in~$H^1_0$ and~$u\in L^4$. Since~$\norm h_4\le CY^{1/4}D^{1/4}$ and~$\norm{v(s)}_4\le C_m s^{-1/4}$ by~\eqref{eq:hls} and~\eqref{eq:basebounds}, we obtain
\begin{equation}\label{eq:en}
 Y'+D\le C(1+Y)\norm v_4^4\le C_m(1+Y)/s\,.
\end{equation}
The coefficient~$C_m/s$ has a divergent integral at zero. We shall compare~$u(s)$ with~$v(s+T)$ for a time shift~$T$ chosen in terms of the maximum of~$Y$. Gallay and Maekawa~\cite{GM} used a time shift of a truncated Oseen vortex to obtain a logarithmic energy estimate in an exterior domain.

\begin{lemma}\label{lem:energy}
For the velocity difference in~\eqref{eq:vh} we have~$\sup_{0\le s\le b}Y(s)\le C_m$, independently of~$b$.
\end{lemma}

\begin{proof}
We first estimate the cost of changing the comparison field. For~$s,T>0$,
\begin{equation}\label{eq:shift}
 \norm{v(s)-v(s+T)}_2^2
 \le2\int_s^{s+T}\norm{S(\sigma)f}_2^2\dd\sigma
 \le C_m\log(1+T/s)\,.
\end{equation}
For~$f_j\in C_c^\infty(H)$ the field~$K_H f_j$ belongs to~$L^2$ by the image cancellation at infinity. The curl identity in the proof of Lemma~\ref{lem:restart} follows from the kernel formula and applies also to these possibly incompatible approximants. Apply the spectral inequality~$(1-e^{-T\lambda})^2\le1-e^{-2T\lambda}$ to~$S_v(s)K_H f_j$. The Stokes energy identity gives the first bound, since~$\norm{\nabla z}_2=\norm{\curl z}_2$ on~$V$. The second follows from~\eqref{eq:basebounds}. Choose~$f_j\to f$ in~$L^1\cap L^p$ and apply the same estimate to~$f_j-f_k$. The shifted differences converge in~$L^2_\sigma$ uniformly for~$s\ge s_0>0$. Convergence of the velocities in~$L^4$ identifies the limit, and the semigroup law passes to the limit. Thus~$v(s)-v(s+T)$ evolves by the Stokes semigroup on~$L^2_\sigma$ from each positive time.

Let~$M=\max_{0\le s\le b}Y(s)$ and choose~$t$ with~$Y(t)=M$. Suppose that~$M>1$. Set
\begin{equation}\label{eq:shiftchoice}
 T=tM\,,\quad \mathcal I=[t/M,t]\,,\quad w(s)=u(s)-v(s+T)\,,\quad Z(s)=\norm{w(s)}_2^2\,.
\end{equation}
By~\eqref{eq:shift},~$\norm{w(s)-h(s)}_2\le E_M=C_m\sqrt{\log(1+M^2)}$ on~$\mathcal I$. We take~$M$ large enough in terms of~$m$ that~$E_M\le\sqrt M/8$. Then
\begin{equation*}
 \sup_{\mathcal I} Z\le(\sqrt M+E_M)^2\,,\quad Z(t)\ge(\sqrt M-E_M)^2\,.
\end{equation*}
The difference~$w-h$ is a Stokes solution of finite energy on~$\mathcal I$. Hence the calculation giving~\eqref{eq:en} applies to~$w$, with~$v(s+T)$ in place of~$v(s)$. It gives
\begin{equation*}
 Z'(s)+\norm{\nabla w(s)}_2^2\le C_m(1+Z(s))/(s+T)\,.
\end{equation*}
The integral of the right side is at most~$C_m(1+M)t/T\le 2C_m$. Integrating backwards from~$t$ and increasing the threshold for~$M$, we find
\begin{equation}\label{eq:dissupper}
 \inf_{\mathcal I} Z\ge M/2\,,\quad
 \int_{\mathcal I}\norm{\nabla w(s)}_2^2\dd s\le4\sqrt M E_M+C_m\,.
\end{equation}

To obtain a lower bound, test~$S_v(r)h(s)$ against a unit vector~$z$ in~$L^2_\sigma$. In~\eqref{eq:hduh} the derivative falls on~$S_v(r+s-\sigma)z$. For~$h\otimes h$, the two mixed products and~$v\otimes v$, use its gradient in~$L^\infty$,~$L^4$ and~$L^2$, respectively. By~\eqref{eq:vsmooth} and~\eqref{eq:gradend}, for~$0<s\le t$ we get
\begin{align}
 \norm{S_v(r)h(s)}_2
 &\le\int_0^s\left(\frac{CM}{r}+
  \frac{C_m\sqrt M}{r^{3/4}\sigma^{1/4}}+
  \frac{C_m}{r^{1/2}\sigma^{1/2}}\right)\dd\sigma\notag\\
 &\le CM\frac{s}{r}+C_m\sqrt M\left(\frac{s}{r}\right)^{3/4}
       +C_m\left(\frac{s}{r}\right)^{1/2}\,.\label{eq:low}
\end{align}
With~$r=\kappa s\sqrt M$, the three terms on the right of~\eqref{eq:low} become~$C\sqrt M/\kappa$,~$C_m \kappa^{-3/4}M^{1/8}$ and~$C_m \kappa^{-1/2}M^{-1/4}$. Since~$\norm{S_v(r)(w-h)}_2\le E_M$ on~$\mathcal I$, we can first fix a large numerical~$\kappa$ and then take~$M$ sufficiently large in terms of~$m$ to obtain~$\norm{S_v(r)w(s)}_2\le\sqrt M/4$. For~$z\in V$ the spectral theorem gives
\begin{equation}\label{eq:high}
 \norm{(I-S_v(r))z}_2\le\sqrt r\,\norm{\nabla z}_2\,.
\end{equation}
Applying this inequality at each time and using~\eqref{eq:dissupper} yields
\begin{equation*}
 \sqrt r\,\norm{\nabla w(s)}_2\ge(1/\sqrt2-1/4)\sqrt M
 \quad\text{for almost every }s\in\mathcal I\,.
\end{equation*}
Consequently
\begin{equation}\label{eq:disslower}
 \int_{\mathcal I}\norm{\nabla w(s)}_2^2\dd s\ge\frac{c\sqrt M}{\kappa}\log M\,.
\end{equation}
The upper bound in~\eqref{eq:dissupper} grows at most as~$C_m\sqrt{M\log M}$ for large~$M$. This contradicts~\eqref{eq:disslower} above a threshold depending only on~$m$.
\end{proof}

\begin{proof}[Proof of Proposition~\ref{prop:uniform}]
By~\eqref{eq:en} and Lemma~\ref{lem:energy},~$\int_{t/2}^t D(s)\dd s\le C_m$. The inequality~$\norm h_4^4\le CYD$ and the bound on~$v$ give
\begin{equation}\label{eq:dyadic}
 \int_{t/2}^t\norm{u(s)}_4^4\dd s\le C_m\,.
\end{equation}
For any~$\rho>0$ there is an~$s\in[t/2,(1-\eta)t]$ such that~$(t-s)^{1/4}\norm{u(s)}_4\le\rho$, where~$\eta=\tfrac12\exp(-(C_m+1)/\rho^4)$. Otherwise the integral in~\eqref{eq:dyadic} would be at least~$\rho^4\log(1/(2\eta))$.

For~$0<d\le t-s$ put~$N(d)=\sup_{0<r\le d}r^{1/4}\norm{u(s+r)}_4$. This function is continuous with~$N(0)=0$. Splitting the time in half in~\eqref{eq:vsmooth} and~\eqref{eq:vdiv} gives~$\norm{S_v(r)\PP\dv Q}_4\le Cr^{-3/4}\norm Q_2$. Restarting~\eqref{eq:hduh} at~$s$ and using~\eqref{eq:beta}, we get~$N(d)\le C\rho+CN(d)^2$. Fix~$\rho$ so that~$4C^2\rho<1$. Then~$N(d)\le 2C\rho$ throughout the interval. As~$t-s\ge\eta t$, this proves the first estimate below,
\begin{equation}\label{eq:uq}
 \norm{u(t)}_4\le C_m t^{-1/4}\,,\quad
 \norm{Q(t)}_p=\norm{u(t)}_{8/3}^2\le C_m t^{-1/4}\,.
\end{equation}
For the second, interpolate~$\norm{h(t)}_2\le C_m$ with~$\norm{h(t)}_4\le C_m t^{-1/4}$ and use~$\norm{v(t)}_{8/3}\le C\norm{S(t)f}_{8/7}\le C_m t^{-1/8}$.

We use two forms of the same source. By~\eqref{eq:velsource} and the identity for~$\dv Q$,
\begin{equation}\label{eq:tensor}
 S(r)\dv F=\curl S_v(r)\PP\dv Q\,,\quad
 \norm{\curl S_v(r)\PP\dv Q}_p\le Cr^{-1}\norm Q_p\,.
\end{equation}
The estimate follows by applying~\eqref{eq:vdiv} and~\eqref{eq:vsmooth} on successive half intervals. Since~$Q\in L^2\cap L^p$, approximation in both spaces by the same smooth compactly supported tensors identifies the two extensions in distributions.

Fix~$b>0$ in the translated interval. By continuity at the new origin,~$N_b=\sup_{0<s\le b}s^{1/4}\norm{\omega(s)}_p$ is finite. For~$0<t\le b$, use~\eqref{eq:tensor} up to~$(1-\delta)t$, where~$0<\delta<1/2$. On the remaining interval use~$\norm{F(s)}_1\le C_m N_b s^{-1/2}$ by~\eqref{eq:uq}. Then
\begin{align*}
 t^{1/4}\norm{\omega(t)}_p
 &\le C_m+C_m t^{1/4}\int_0^{(1-\delta)t}(t-s)^{-1}s^{-1/4}\dd s\\
 &\quad+C_m N_b t^{1/4}\int_{(1-\delta)t}^t(t-s)^{-3/4}s^{-1/2}\dd s\\
 &\le C_{m,\delta}+C_m\delta^{1/4}N_b\,.
\end{align*}
Choose~$\delta$ in terms of~$m$ so that~$C_m\delta^{1/4}\le1/2$. Taking the supremum gives~$N_b\le C_m$. Now~\eqref{eq:basebounds} and~\eqref{eq:beta} give~$\norm{\omega(t)}_1\le C_m$.

For completeness,~$\norm{F(s)}_1\le C_m s^{-1/2}$ gives~$\norm{\omega(s)}_{12/7}\le C_m s^{-5/12}$ by~\eqref{eq:beta}. Thus~$\norm{F(s)}_{3/2}\le C_m s^{-5/6}$ and~$\norm{\omega(s)}_3\le C_m s^{-2/3}$ by~\eqref{eq:hls} and~\eqref{eq:smoothing}. Splitting the velocity kernel at radius~$\sqrt s$ gives~$\norm{u(s)}_\infty\le C_m s^{-1/2}$ and hence~$\norm{F(s)}_3\le C_m s^{-7/6}$. In~\eqref{eq:mild} the~$L^1$ to~$L^\infty$ estimate up to~$t/2$ and the~$L^3$ to~$L^\infty$ estimate thereafter give
\begin{equation*}
 \norm{\omega(t)}_\infty\le C_m\left(t^{-1}+
 t^{-3/2}\int_0^{t/2}s^{-1/2}\dd s+
 t^{-7/6}\int_{t/2}^t(t-s)^{-5/6}\dd s\right)\le C_m' t^{-1}\,.
\end{equation*}
Weak Young's inequality gives the velocity bound in weak~$L^2$. Translating back proves~\eqref{eq:restartbound}. If~$a$ is a left endpoint, take interior starting times tending to~$a$ and use continuity in~$L^1$.
\end{proof}

\subsection{Decay without moment assumptions}

\begin{proof}[Proof of Theorem~\ref{thm:main}\textup{(iii)}]
For the solution in Theorem~\ref{thm:main}, the limit of~$\norm{\omega_\mu(a)}_1$ as~$a\downarrow0$ is at most~$2\tv\mu$ by~\eqref{eq:masslimit}. Letting~$a\downarrow0$ in~\eqref{eq:restartbound} and interpolating gives~\eqref{eq:uniform}.

For the linear evolution Abe~\cite{Abe} proved decay in all the scaled norms. In fact, since~$\K$ vanishes at source height zero, integrating its normal source derivative from~$0$ to~$y_2$ and using~\eqref{eq:K2} gives
\begin{equation}\label{eq:linearinf}
 t^{1-1/q}\norm{S(t)\mu}_q
 \le C_q\int_H\min(1,y_2/\sqrt t)\dd|\mu|(y)\longrightarrow0\quad(t\to\infty)\,.
\end{equation}
We also used the uniform bound on the undifferentiated kernel.

Restart at a fixed positive time, translate it to zero and use~\eqref{eq:vh}. Then~$s^{1/4}\norm{v(s)}_4\to0$ by~\eqref{eq:linearinf} applied to~$f$. Lemma~\ref{lem:energy} and~\eqref{eq:en} give~$Y'(s)+D(s)\le o(s^{-1})$. Suppose~$L=\limsup_{t\to\infty}Y(t)>0$ and choose~$t_n\to\infty$ with~$Y(t_n)\to L$. On~$[t_n/2,t_n]$ we have~$Y(s)\ge Y(t_n)-o(1)$ uniformly, and
\begin{equation*}
 0\le\int_{t_n/2}^{t_n}D(s)\dd s\le Y(t_n/2)-Y(t_n)+o(1)\longrightarrow0\,.
\end{equation*}
In~\eqref{eq:low} take~$M=\sup Y$ and~$r=\kappa s$ with~$\kappa$ large enough that~$\norm{S_v(r)h(s)}_2\le\sqrt L/4$. By~\eqref{eq:high},~$D(s)\ge cL/(\kappa s)$ on those intervals for all large~$n$, a contradiction. Thus~$\norm{h(t)}_2\to0$. Since~$\sqrt t\,\norm{h(t)}_\infty$ is bounded by~\eqref{eq:restartbound} and the linear estimates, interpolation gives~$t^{1/4}\norm{h(t)}_4\to0$. In the original time variable we obtain~${t^{1/4}\norm{u(t)}_4\to0}$.

Combining this limit with~\eqref{eq:uniform} gives
\begin{equation*}
 \sqrt t\,\norm{F(t)}_1
 \le \big(t^{1/4}\norm{u(t)}_4\big)\big(t^{1/4}\norm{\omega(t)}_p\big)
 \longrightarrow0\,.
\end{equation*}
In~\eqref{eq:integral} the nonlinear term in~$L^1$ is bounded by
\begin{equation*}
 C\int_0^1\frac{\sqrt{tr}\,\norm{F(tr)}_1}{\sqrt{r(1-r)}}\dd r\longrightarrow0
\end{equation*}
by dominated convergence. Together with~\eqref{eq:linearinf} this gives~$\norm{\omega(t)}_1\to0$. Interpolation yields decay for every finite~$q$. Splitting the Biot--Savart integral gives~$\norm u_\infty\le C\norm\omega_1^{1/2}\norm\omega_\infty^{1/2}$, so~${\sqrt t\,\norm{u(t)}_\infty\to0}$ and~${t^{7/6}\norm{F(t)}_3\to0}$. The same two estimates on either side of~$t/2$ as in the proof of Proposition~\ref{prop:uniform} give~${t\norm{\omega(t)}_\infty\to0}$. The weak~$L^2$ bound by~$C\norm\omega_1$ completes the proof.
\end{proof}

The convergence in~\eqref{eq:decay} is for each fixed measure. Dilating a nonzero initial measure by~$x\mapsto\lambda x$ preserves its total variation and replaces the scaled norm at time~$\lambda^2t$ by the original scaled norm at~$t$. Thus the convergence cannot be uniform on any ball about zero of positive radius.

\subsection{Recovery of the trace and the zero solution}\label{sec:unique}

Suppose that a mild solution~$\omega$ on~$(0,T)$ satisfies~\eqref{eq:seq}. By the uniform boundedness principle,~$\sup_n\norm{\omega(t_n)}_1<\infty$. Apply Proposition~\ref{prop:uniform} with~$a=t_n<t$ and let~$n\to\infty$. In particular,
\begin{equation}\label{eq:apriori}
 \sup_{0<t<T}\big(\norm{\omega(t)}_1+t^{1/4}\norm{\omega(t)}_p\big)<\infty\,.
\end{equation}
For~$\varphi\in C_c^\infty(H)$ the interior equation and~\eqref{eq:hls} give
\begin{equation*}
 \left|\frac{\dd}{\dd t}\int_H\varphi\,\omega(t)\dd x\right|
 \le \norm{\Delta\varphi}_\infty\norm{\omega(t)}_1+
 C\norm{\nabla\varphi}_\infty\norm{\omega(t)}_p^2\,.
\end{equation*}
The right side is integrable at zero. Hence the pairing has a limit, which~\eqref{eq:seq} identifies. Density and~\eqref{eq:apriori} give~\eqref{eq:trace}. By Lemma~\ref{lem:integral},~$W=E\omega$ satisfies~\eqref{eq:integral} on every shorter interval.

In particular, if~$\liminf_{t\downarrow0}\norm{\omega(t)}_1<\infty$, the solution has a unique finite interior trace. Indeed, a bounded sequence of these measures has a weak-star convergent subsequence since~$C_0(H)$ is separable.

At an interior point, parabolic rescaling can retain a single vortex. Under rescaling about the wall, the limiting linear term is zero. Lemma~\ref{lem:zero} then rules out a nonzero mild limit on the half-plane.

\begin{lemma}\label{lem:zero}
Suppose that a mild solution on~$(0,b)$ satisfies
\begin{equation}\label{eq:zeroduh}
 \omega(t)=-\int_0^t S(t-s)\dv (u\omega)(s)\dd s\,,\quad
 \sup_{0<t<b}t^{1/4}\norm{\omega(t)}_p<\infty\,.
\end{equation}
Then~$\omega=0$.
\end{lemma}

\begin{proof}
Set~$Q=u\otimes u$. By~\eqref{eq:hls},~$\norm{Q(s)}_2\le Cs^{-1/2}$. The integral
\begin{equation}\label{eq:energyzero}
 U(t)=-\int_0^t S_v(t-s)\PP\dv Q(s)\dd s
\end{equation}
has~$L^2$ norm at most~$C\int_0^t(t-s)^{-1/2}s^{-1/2}\dd s=C\pi$ by~\eqref{eq:vdiv}. At each positive time~\eqref{eq:tensor} holds. Truncating the time integral and then passing to the limit in distributions gives~$\curl U=\omega$. Indeed, the integrals converge in~$L^2$ for the velocity and in~$L^1$ for the curl by~\eqref{eq:basebounds}. Both~$U$ and~$u$ are solenoidal with zero normal trace. The reflection argument following~\eqref{eq:vh} gives~$u=U$.

On any compact interval of positive times,~$u\in L^2_t V$ with~$\partial_tu\in L^2_t V'$ by the Stokes equation with source~$-\PP\dv Q$. Testing with~$u$ gives
\begin{equation}\label{eq:exactenergy}
 \norm{u(t)}_2^2+2\int_s^t\norm{\nabla u(r)}_2^2\dd r=\norm{u(s)}_2^2\,,\quad 0<s<t<b\,.
\end{equation}
The uniform energy bound implies finite dissipation down to zero. Thus~$Q\in L^2(0,b;L^2)$ by~$\norm Q_2^2\le C\norm u_2^2\norm{\nabla u}_2^2$. Splitting~\eqref{eq:energyzero} at~$(1-\delta)t$ for~$0<\delta<1/2$, we obtain
\begin{equation*}
 \norm{u(t)}_2\le C\sqrt{\log(1/\delta)}
 \left(\int_0^t\norm{Q(s)}_2^2\dd s\right)^{1/2}+C\sqrt\delta\,.
\end{equation*}
We used Cauchy--Schwarz on the first interval and~$\norm{Q(s)}_2\le Cs^{-1/2}$ on the second. Letting first~$t\downarrow0$ and then~$\delta\downarrow0$ gives the strong zero trace in~$L^2$. Equation~\eqref{eq:exactenergy} now yields~$u=0$ and hence~$\omega=0$.
\end{proof}

\subsection{Parabolic rescaling and uniqueness}\label{sec:rescale}

We allow an additional linear term~$b$ for use in Appendix~\ref{sec:dist}. The case~$b=0$ suffices for Theorem~\ref{thm:main}.

\begin{lemma}\label{lem:blow}
Let~$0<T<\infty$ and~$\mu\in\M(H)$. Assume that~$b\in X_T^0$,~$b=EJb$ and~$Jb(t)=S(t-s)Jb(s)$ for~$0<s<t\le T$, with~$Jb(s)\in L^1_\perp(H)$. If the zero extension~$W\in X_T$ of a mild solution satisfies
\begin{equation}\label{eq:augmented}
 W=a-\D_H B(W,W)\,,\quad a=a_\mu+b\,,
\end{equation}
then
\begin{equation}\label{eq:blowconclusion}
 \lim_{t\downarrow0}t\norm{W(t)-a(t)}_\infty=0\,,\quad W-a\in X_T^0\,.
\end{equation}
\end{lemma}

\begin{proof}
At unit time~\eqref{eq:kernelpoint} implies~$\sup_x\norm{\K(x,\cdot,1)}_4<\infty$, since the fourth power of the correction has horizontal integral at most~$C(1+y_2)^{-3}$. Consequently
\begin{equation}\label{eq:linearlift}
 \norm{S(t)f}_\infty\le Ct^{-3/4}\norm f_p\,,\quad
 t\norm{b(t)}_\infty\le Ct^{1/4}\norm{b(t/2)}_p\longrightarrow0\,.
\end{equation}
Interpolation gives the corresponding smallness for~$p\le q\le\infty$. For~$F=u\omega$,~\eqref{eq:bilinear} gives~$\norm{F(s)}_1\le Cs^{-1/2}$ and~$\sup_s\norm{W(s)-a(s)}_1<\infty$. As in Proposition~\ref{prop:endpoint}, the bounds on~$\omega$ in~$L^{12/7}$ and~$L^3$ follow using only the linear estimates for~$q\ge p$. To bound the velocity, split at~$\sqrt s$ and use the far kernel in~$L^4$. This gives
\begin{equation}\label{eq:nearfar}
 \norm{u(s)}_\infty\le C\big(s^{1/6}\norm{\omega(s)}_3+s^{-1/4}\norm{\omega(s)}_p\big)
 \le Cs^{-1/2}\,.
\end{equation}
Thus~$\norm{F(s)}_3\le Cs^{-7/6}$ and~$\norm{\omega(s)}_\infty\le Cs^{-1}$ by the two estimates on either side of~$s/2$.

Suppose that the first limit in~\eqref{eq:blowconclusion} fails. Take~$t_n\downarrow0$ and~$x_n\in H$ with~$t_n|W(t_n,x_n)-a(t_n,x_n)|\ge c>0$. We use the continuous representatives obtained below. Put~$\lambda_n=\sqrt{t_n}$. After passage to a subsequence, either~$x_{n,2}/\lambda_n\to\infty$ or~$x_{n,2}/\lambda_n\to d\in[0,\infty)$. In the first case set~$c_n=x_n$, in the second~$c_n=(x_{n,1},0)$. The domains~$H_n=(H-c_n)/\lambda_n$ exhaust~$\R^2$ locally in the first case and equal~$H$ in the second. Denote the limiting domain by~$\mathcal O$. Set
\begin{align*}
 \Omega_n(s,y)&=t_n\omega(t_ns,c_n+\lambda_n y)\,,\quad
 U_n(s,y)=\lambda_n u(t_ns,c_n+\lambda_n y)\,,\\
 L_n(s,y)&=t_na(t_ns,c_n+\lambda_n y)\,,\quad F_n=U_n\Omega_n\,.
\end{align*}
On every interval~$0<s\le b_0$ the following bounds hold with a common constant for all sufficiently large~$n$,
\begin{equation}\label{eq:rescalebound}
 s^{1/4}\norm{\Omega_n}_p+s\norm{\Omega_n}_\infty+\sqrt s\,\norm{U_n}_\infty
 +\sqrt s\,\norm{F_n}_1+s^{7/6}\norm{F_n}_3\le C\,.
\end{equation}
The rescaled equation has the same form as~\eqref{eq:augmented}, with the half-plane kernel translated to~$H_n$.

Fix~$0<d_0<b_0$. Lemma~\ref{lem:linear} and~\eqref{eq:linearlift} give
\begin{equation*}
 \sup_{d_0\le s\le b_0}
 \left\|L_n(s)-\sum_j\alpha_j G_s\left(\,\cdot-\frac{z_j-c_n}{\lambda_n}\right)\right\|_\infty
 \longrightarrow0\,.
\end{equation*}
Here~$L_n$ is defined on the plane by zero extension. On the closed half-plane we use the one-sided continuous representatives obtained by restarting the linear evolution at rescaled time~$d_0/2$. The supremum estimate extends to the wall from the interior. The uniform estimate follows by using the small-time limits up to~$b_0t_n$ and~$s^{-1}\le d_0^{-1}$. Pass to a diagonal subsequence along which each rescaled centre has a finite limit or escapes to infinity. The distance between any two fixed distinct centres tends to infinity under this rescaling. If~$\mathcal O=H$, the height of each fixed centre tends to infinity. Since~$\sum_j|\alpha_j|<\infty$, the linear terms converge locally uniformly to~$L$, where~$L=0$ in the half-plane and~$L=0$ or~$L(s)=\alpha G_s(\cdot-z)$ in the whole plane.

We next prove local uniform convergence of a subsequence of~$\Omega_n$, up to the wall when~$\mathcal O=H$. In the integral at time~$s\in[d_0,b_0]$ discard the intervals~$\sigma<\delta$ and~$s-\sigma<\delta$, with~$0<\delta<d_0/2$. By~\eqref{eq:rescalebound} and~\eqref{eq:smoothing}, the respective errors in~$L^\infty$ are bounded by
\begin{equation*}
 C_{d_0}\int_0^\delta\sigma^{-1/2}\dd\sigma\,,\quad
 C_{d_0}\int_0^\delta r^{-5/6}\dd r\,.
\end{equation*}
For~$\delta\le r\le b_0$ the kernel~$\nabla_y\K(x,y,r)$ and its first derivatives in~$x,r$ are uniformly bounded, including at~$x_2=0$. Indeed, in~\eqref{eq:poissonkernel} the horizontal Fourier multiplier is~$e^{-r\xi^2-\ell|\xi|}$ for~$\ell\ge0$. Differentiation introduces only powers of~$\xi$ and~$|\xi|$. The vertical Gaussian derivatives are integrable in the integration variable uniformly in~$x_2$, and the upper endpoint term from differentiation in~$y_2$ is bounded. The bounds are unchanged by translation. The middle integral is thus equicontinuous by the~$L^1$ bound on~$F_n$ there, including the change in its moving endpoint. These truncations give the continuous representatives used above. Letting~$\delta\downarrow0$ and applying the Arzel\`a--Ascoli theorem on compact sets gives the asserted convergence to a function~$\Omega$.

By~\eqref{eq:compatible}, the zero extension of~$U_n$ is the whole-plane velocity of the zero extension of~$\Omega_n$. The kernel is locally integrable and its~$L^4$ norm outside radius~$R$ is at most~$CR^{-1/2}$. Thus~\eqref{eq:rescalebound} gives local uniform convergence of the velocities to~$U$. In the half-plane one may also pass to the limit separately in the two terms of~\eqref{eq:velocity}, so~$U=K_H\Omega$ with zero boundary values. In the plane~$U=K\Omega$.

For the middle time interval and compact observation sets in the half-plane,~$\nabla_y\K$ tends uniformly to zero as~$|y|\to\infty$ by~\eqref{eq:kernelpoint}. In the whole-plane case the wall correction tends uniformly to zero by the vertical Gaussian factor in the same estimate. The free kernel derivative has a uniform Gaussian tail. Thus the~$L^1$ bounds on~$F_n$ justify spatial truncation in the middle integral. Passing to the limit and restoring both discarded intervals gives
\begin{equation}\label{eq:limiteqn}
 \Omega(s)=L(s)-\int_0^s S_{\mathcal O}(s-\sigma)\dv(U\Omega)(\sigma)\dd\sigma\,,
\end{equation}
where~$S_H=S$ and~$S_{\R^2}(r)=e^{r\Delta}$. The bounds in~\eqref{eq:rescalebound} pass to the limit by Fatou's lemma. In particular,~\eqref{eq:limiteqn} and~\eqref{eq:beta} give~$\sup_s\norm{\Omega(s)}_1<\infty$.

For clarity, the convergence on compact sets suffices to obtain a mild solution in the global spaces. Truncation in space gives strong measurability of~$U\Omega$ in~$L^1\cap L^3$. The integral in~\eqref{eq:limiteqn} is continuous for positive times in~$L^1\cap L^p$ by the argument after~\eqref{eq:beta}, and in~$L^\infty$ by the two time truncations and the uniform derivative bounds above. The semigroup law gives the positive-time formula. In the half-plane the range of the integral lies in~$L^1_\perp$, which is closed in~$L^1$.

If~$\mathcal O=H$, Lemma~\ref{lem:zero} gives~$\Omega=0$. If~$\mathcal O=\R^2$, then for~$\varphi\in C_c^\infty(\R^2)$,
\begin{equation*}
 |\langle\Omega(s)-L(s),\varphi\rangle|
 \le\norm{\nabla\varphi}_\infty\int_0^s\norm{U\Omega}_1\dd\sigma
 \le C\sqrt s\,\norm{\nabla\varphi}_\infty\,.
\end{equation*}
The uniform~$L^1$ bound extends the initial trace to tests in~$C_0(\R^2)$. The whole-plane uniqueness theorem of Gallagher and Gallay~\cite[Theorem~1.1]{GG} applies to this mild solution, continuous in~$L^1\cap L^\infty$ for positive times and bounded in~$L^1$. Both zero and the single Oseen vortex solve the corresponding equations, so~$\Omega=L$.

In both cases this contradicts the choice of~$x_n$ at rescaled time~$1$. The observation point is zero in the plane and tends to~$(0,d)$ in the half-plane, where the convergence includes~$d=0$. The first assertion of~\eqref{eq:blowconclusion} follows. The second follows from
\begin{equation*}
 t^{1/4}\norm{W(t)-a(t)}_p
 \le\norm{W(t)-a(t)}_1^{3/4}\big(t\norm{W(t)-a(t)}_\infty\big)^{1/4}\,.\qedhere
\end{equation*}
\end{proof}

\begin{proof}[Completion of the proof of Theorem~\ref{thm:main}\textup{(i)}]
Let~$\omega'$ satisfy~\eqref{eq:seq}. By~\eqref{eq:apriori} and Lemma~\ref{lem:integral} its extension satisfies~\eqref{eq:augmented} with~$b=0$. Lemma~\ref{lem:blow} gives
\begin{equation}\label{eq:smallcritical}
 t^{1/4}\norm{\omega'(t)-S(t)\mu}_p\longrightarrow0\,.
\end{equation}
Thus~$w'=E\omega'-a_\mu$ and~$w=E\omega_\mu-a_\mu$ both solve~\eqref{eq:fixed} on a short interval. With~$M=1+\tv\mu$, Proposition~\ref{prop:multi} gives
\begin{equation*}
 \xt{w'-w}\le L(M)C_B\big(\xt{w'}+\xt w\big)\xt{w'-w}\,.
\end{equation*}
Both norms in parentheses tend to zero with~$T$. The solutions coincide first for small time and then on their common interval by positive-time uniqueness.
\end{proof}

In particular the two limits
\begin{align}
 \lim_{t\downarrow0}t^{1/4}\norm{\omega'(t)-S(t)\mu}_{4/3}&=0\,,\label{eq:uniquecritical}\\
 \lim_{t\downarrow0}\norm{\omega'(t)-S(t)\mu}_1&=0\label{eq:uniqueone}
\end{align}
hold for every solution satisfying~\eqref{eq:seq}. Conversely,~\eqref{eq:uniqueone} determines the trace by Lemma~\ref{lem:linear}. The limit~\eqref{eq:uniquecritical} alone is insensitive to any change of the atomless part, by~\eqref{eq:atoms}.

For~$\mu=\alpha\delta_z+\mu_c$ as in~\eqref{eq:mixed}, the construction using the exact single vortex gives the same solution. Indeed~\eqref{eq:mixedw} has an inverse for its linear part by the decomposition of~$I+\D_H L_{o+b}$ and the Neumann-series argument in Sect.~\ref{sec:local}. Its constant term lies in~$X_T^0$. The contraction used in~\eqref{eq:fixed} gives~$\theta\in X_T^0$ with~$\norm{\theta(t)}_1\to0$ by~\eqref{eq:vanish}. By~\eqref{eq:mixedw},~$\theta$ is a sum of terms in the range of~$\D_H$. Thus~$\theta(t)\in E L^1_\perp(H)$ by~\eqref{eq:source}. Adding back~$o+b$ gives~\eqref{eq:integral}. By the Stokes approximation in~\cite{DG} the resulting solution satisfies condition~\eqref{eq:uniqueone}. In particular,
\begin{equation*}
 \norm{\omega(t)-\Omega_\alpha(t)-S(t)\mu_c}_1+
 t^{1/4}\norm{\omega(t)-\Omega_\alpha(t)-S(t)\mu_c}_p\longrightarrow0\,.
\end{equation*}

\subsection{Dependence on the initial vorticity}\label{sec:stable}

We use the norm of the linear solution as the norm on the data. This avoids differentiating a decomposition of the measure into moving point masses and an atomless part.

\begin{proof}[Proof of Theorem~\ref{thm:second}\textup{(i)}]
For~$T=\infty$ define~$X_\infty,Y_\infty$ by~\eqref{eq:spaces} with the supremum over all positive times. In~$X_\infty^0,Y_\infty^0$ require the weighted quantities to tend to zero at both ends. Estimates~\eqref{eq:bilinear} and~\eqref{eq:vanish} remain valid, with vanishing also at infinity in~\eqref{eq:vanish}. For the latter assertion substitute~$s=tr$ in~\eqref{eq:beta} and use dominated convergence. By~\eqref{eq:linearinf} all linear trajectories have vanishing weighted norm at infinity.

Fix~$0<T\le\infty$ and let~$\mathcal A_T$ be the closure of~$\{a_\nu:\nu\in\M(H)\}$ in~$X_T$. Write~$W_\mu=E\omega_\mu$ and~$w_\mu=W_\mu-a_\mu$. Consider
\begin{equation}\label{eq:analytic}
 \mathcal F(a,w)=w+\D_H B(a+w,a+w)\,,\quad
 (a,w)\in\mathcal A_T\times X_T^0\,.
\end{equation}
Lemma~\ref{lem:forcing} gives~$\D_H B(a_\nu,a_\nu)\in X_T^0$ for finite~$T$. For~$T=\infty$, the weighted norm of the full flux~$B(a_\nu,a_\nu)$ vanishes at infinity by~\eqref{eq:linearinf}. Dominated convergence in~\eqref{eq:beta} gives the same conclusion for the integral. By closure and~\eqref{eq:bilinear} the same holds on~$\mathcal A_T$. Polarization gives a bounded symmetric bilinear map for the quadratic term in~$a$. The terms containing~$w$ belong to~$X_T^0$ by~\eqref{eq:vanish}. Hence~$\mathcal F$ is a continuous polynomial into~$X_T^0$, and~$\mathcal F(a_\mu,w_\mu)=0$.

The derivative of~\eqref{eq:analytic} in~$w$ at this point is~$P=I+\D_H L_{W_\mu}$. On~$(0,\delta]$, Proposition~\ref{prop:multi} and the smallness of~$\norm{w_\mu}_{X_\delta}$ give a bounded inverse by a Neumann series. To solve~$Pz=g$ beyond~$\delta$, suppose that~$z$ has been found up to~$c\ge\delta$. Split the integral at~$c$. The part over~$(0,c)$ is known and continuous through~$c$ by the truncation argument after~\eqref{eq:beta}. On~$[c,c+h]$ the remaining integral has operator norm at most
\begin{equation*}
 C h^{1/4}\sup_{c\le s\le c+h}\norm{W_\mu(s)}_p
\end{equation*}
on continuous~$L^p$-valued functions, by integration of~$(t-s)^{-3/4}$. Finitely many such intervals give a bounded inverse up to any finite time. For~$T=\infty$, decay in~\eqref{eq:decay} allows us to choose~$R$ with~${2C_B\sup_{s\ge R}s^{1/4}\norm{W_\mu(s)}_p<1/2}$. The part over~$[R,t]$ is then a contraction in the weighted norm and preserves vanishing at infinity. For~$t>2R$ the weighted norm at time~$t$ of the known part is at most~$C\sqrt{R/t}\,\norm{W_\mu}_{X_R}\norm z_{X_R}$. This proves invertibility on~$X_T^0$ in both cases.

The analytic implicit function theorem gives a local analytic map~$a\mapsto w(a)$. For~$a=a_\nu$ with~$\nu\in\M(H)$, Lemma~\ref{lem:integral} gives a mild solution. Its remainder is
\begin{equation*}
 w=-\D_H B(a_\nu,a_\nu)-\D_H\big(L_{a_\nu}w+B(w,w)\big)\,.
\end{equation*}
The first term tends to zero in~$L^1$ by Lemma~\ref{lem:forcing}, and the second by~\eqref{eq:vanish}. The initial trace is~$\nu$, so Theorem~\ref{thm:main} identifies~$w$ with~$w_\nu$. Restriction to the linear trajectories gives real analyticity in~$d_T$.

We now estimate the linear and bilinear maps in the remaining weighted norms. For the linear term,~\eqref{eq:combine} and~\eqref{eq:linearlift} give
\begin{equation*}
 t\norm{S(t)\nu}_\infty\le Ct^{1/4}\norm{S(t/2)\nu}_p\le C d_T(\nu,0)\,.
\end{equation*}
Fix~$r>0$. For~$t>r$ we have~$S(t)\nu=S(r)S(t-r)\nu$. Since~$S(r)$ is bounded from~$L^p$ to~$L^\infty$, continuity in~$L^p$ at positive times gives continuity in~$L^\infty$. For~$p\le q\le\infty$, interpolation with~\eqref{eq:dist} gives~$\norm{S(\cdot)\nu}_{\mathcal V_T^q}\le C_q d_T(\nu,0)$. By density,~$J$ maps~$\mathcal A_T$ boundedly into~$\mathcal V_T^q$.

Since~$a=EJa$ and the integral takes values in the range of~$E$, the equation implies~$W=EJW$ for~$W=a+w(a)$. The integral~$-\D_H B(W,W)$ is analytic with values, after restriction, in~$\mathcal V_T^q$ for~$1\le q<2$ by~\eqref{eq:beta}. Thus~$JW$ is analytic in~$\mathcal V_T^{12/7}$. In particular, the flux~$F=JB(W,W)$ satisfies
\begin{align*}
 s^{5/6}\norm{F(s)}_{3/2}
 &\le C\big(s^{5/12}\norm{W(s)}_{12/7}\big)^2\,,\\
 s^{7/6}\norm{F(s)}_3
 &\le C\big(s^{2/3}\norm{W(s)}_3+s^{1/4}\norm{W(s)}_p\big)
             s^{2/3}\norm{W(s)}_3\,.
\end{align*}
The first bound follows from~\eqref{eq:hls} with~$r=12/7$. Integrating against~$(t-s)^{-5/6}$ in~\eqref{eq:smoothing} gives analyticity of~$JW$ in~$\mathcal V_T^3$.

For the second bound we split the whole-plane kernel~$k$ as in~\eqref{eq:nearfar}. Its~$L^{3/2}$ norm on~$B(0,\sqrt s)$ is~$Cs^{1/6}$ and its~$L^4$ norm outside this ball is~$Cs^{-1/4}$. Hence
\begin{equation*}
 \norm{K W(s)}_\infty
 \le C\big(s^{1/6}\norm{W(s)}_3+s^{-1/4}\norm{W(s)}_p\big)\,.
\end{equation*}
Multiplying by~$s^{7/6}\norm{W(s)}_3$ gives the second bound since~$F=J((KW)W)$.

For the~$L^\infty$ endpoint use~$\sqrt s\,\norm{F(s)}_1$ on~$(0,t/2)$ and~$s^{7/6}\norm{F(s)}_3$ on~$(t/2,t)$. The resulting integral bounds are those in the proof of Proposition~\ref{prop:uniform}. Positive-time continuity in~$L^\infty$ follows by truncating the last~$\varepsilon$ units of time, with error~$O(\varepsilon^{1/6})$ on compact positive-time intervals, and using~\eqref{eq:combine} and~\eqref{eq:basebounds} on the rest.

These bounds give analyticity also in the intersections of the target spaces, since the pairs representing the same distribution form a closed subspace of the product. Interpolation proves the intermediate assertions. With the total variation norm,~\eqref{eq:basebounds} also controls the linear trajectory for~$1\le q<p$. The weak Young inequality now gives the result for the velocity.
\end{proof}

The range~$q\ge p$ for the full vorticity is sharp in the distance~$d_T$. Fix~$1\le q<p$ and take a nonzero~$f\in C_c^\infty(H)$ and~$0<t_*<T$ with~$S(t_*)f\ne0$. Denote horizontal translation by~$\tau_h$ and put
\begin{equation*}
 \nu_N=N^{-1/q}\sum_{j=1}^N\tau_{jR_N} f\dd x\,.
\end{equation*}
The set of~$t^{1/4}S(t)f$ for~$0<t\le T$ is relatively compact in~$L^p$ by continuity,~\eqref{eq:atoms} and~\eqref{eq:linearinf}. Truncate all these functions and~$S(t_*)f$ to a common ball with errors below~$N^{-2}$ in~$L^p$ and~$L^q$, respectively. Choose~$R_N$ larger than its diameter. The translated truncations have disjoint supports, and horizontal translation commutes with~$S(t)$. Hence
\begin{equation*}
 d_T(\nu_N,0)\le C N^{1/p-1/q}+N^{1-1/q}N^{-2}\longrightarrow0\,,\quad
 \norm{S(t_*)\nu_N}_q\longrightarrow\norm{S(t_*)f}_q>0\,.
\end{equation*}
The nonlinear remainder tends to zero at~$t_*$ in~$L^q$ by Theorem~\ref{thm:second}\textup{(i)}. Thus the full solution map fails to be continuous at zero in this topology. For~$q>1$ the total variations in the example grow with~$N$.

\begin{proof}[Proof of Theorem~\ref{thm:second}\textup{(ii)}]
Fix the reference measure~$\mu$ and set~$M=1+\tv\mu$,~$L=L(M)\ge1$. Choose~$C_S\ge1$ such that
\begin{equation*}
 \xt{a_\nu}+\sup_{0<t\le T}\norm{a_\nu(t)}_1\le C_S\tv\nu\,.
\end{equation*}
For~$\tv\nu,\tv\eta\le M$, Lemma~\ref{lem:forcing} gives~$f_\nu,f_\eta\in X_T^0$ separately. By the formula before cancellation in~\eqref{eq:fmu},
\begin{equation}\label{eq:forcingdifference}
 \xt{f_\nu-f_\eta}\le2C_B C_S^2 M\tv{\nu-\eta}\,.
\end{equation}
Here we used bilinearity and~$a_\nu-a_\eta=a_{\nu-\eta}$.

Set~$r=(8LC_B)^{-1}$ and choose~$\epsilon>0$ depending only on~$M$ such that
\begin{equation*}
 \epsilon\le1\,,\quad C_S\epsilon\le r\,,\quad
 2LC_B C_S^2M\epsilon\le\frac r4\,.
\end{equation*}
Choose~$T\le T_0(\mu)$ so that~$L\xt{f_\mu}\le r/4$. For~$\tv{\nu-\mu}\le\epsilon$ keep the operator~$\mathcal P_\mu$ fixed and consider
\begin{equation*}
 \mathcal T_\nu(w)=\mathcal P_\mu^{-1}
 \big(f_\nu-\D_H L_{a_\nu-a_\mu}w-\D_H B(w,w)\big)\,.
\end{equation*}
For~$a_\nu-a_\mu\in X_T$ and~$w\in X_T^0$, both terms of~$L_{a_\nu-a_\mu}w$ belong to~$Y_T^0$ by~\eqref{eq:bilinear}. On the ball of radius~$r$ in~$X_T^0$ we have
\begin{align*}
 \xt{\mathcal T_\nu(w)}&\le\frac r2+LC_B(2C_S\epsilon r+r^2)\le\frac{7r}8\,,\\
 \xt{\mathcal T_\nu(w)-\mathcal T_\nu(v)}
 &\le 2LC_B(C_S\epsilon+r)\xt{w-v}\le\frac12\xt{w-v}\,.
\end{align*}
The fixed point~$w_\nu$ gives~\eqref{eq:integral} with datum~$\nu$. Equations~\eqref{eq:starflux}--\eqref{eq:short} apply with this datum, so uniqueness identifies~$a_\nu+w_\nu$ with~$E\omega_\nu$ on the entire interval.

Comparing two such fixed points and absorbing half of their difference gives, by~\eqref{eq:forcingdifference},
\begin{equation*}
 \xt{w_\nu-w_\eta}\le4LC_B C_S(C_S M+r)\tv{\nu-\eta}\,.
\end{equation*}
Adding the Stokes terms yields the required~$X_T$ estimate. Subtracting~\eqref{eq:integral} for the two data gives
\begin{equation*}
 \sup_{0<t\le T}\norm{\omega_\nu(t)-\omega_\eta(t)}_1
 \le C_S\tv{\nu-\eta}+2C_B(C_S M+r)\xt{E\omega_\nu-E\omega_\eta}\,.
\end{equation*}
The weak~$L^2$ velocity estimate follows by the weak Young inequality.
\end{proof}

\section{Large-time profiles}\label{sec:profile}

Fujigaki and Miyakawa~\cite{FM} obtained a velocity expansion in a half-space for localized initial velocities. In two dimensions its tangential coefficient involves the first vertical moment of the horizontal velocity and the integral of~$u_1u_2$ in space and time. For a point vortex the initial velocity is singular at its centre. We work directly with the vorticity and use the cancellation of the first normal derivative of the Stokes kernel at the wall.

\subsection{Stokes expansion and integrability of the kinetic energy}

\begin{lemma}\label{lem:secondkernel}
For~$1\le q\le\infty$,
\begin{align}
 \norm{\K(\cdot,y,t)}_q&\le C_q t^{-1+1/q}\min(1,y_2^2/t)\,,\label{eq:kernelquadratic}\\
 \norm{\nabla_y^2\K(\cdot,y,t)}_q&\le C_q t^{-2+1/q}\,.\label{eq:kernelhessian}
\end{align}
At unit time the second source derivatives are continuous in~$y\in\overline H$ with values in~$L^1\cap L^\infty$. At~$y=0$ the only nonzero entry is~$\partial_{y_2}^2\K(\cdot,0,1)=2\Psi$.
\end{lemma}

\begin{proof}
By translation and scaling it suffices to consider~$y=(0,h)$ and~$t=1$. Write~$g=\ga_1$,~$V_\ell=P_\ell*g$ and~$V_\ell'=\partial_\ell V_\ell$. Differentiating~\eqref{eq:stokeskernel} and~\eqref{eq:poissonkernel}, including the upper endpoint, gives
\begin{align}
 \partial_h\K(x,(0,h),1)
 &=g(x_1)\big(g'(x_2+h)-g'(x_2-h)\big)\notag\\
 &\quad+2\int_0^h g'(x_2+s)V_{h-s}'(x_1)\dd s\,.\label{eq:firstcancel}
\end{align}
At~$h=0$ both the kernel and this derivative vanish. Since~$V_0'=-|D_1|g$, a second differentiation at zero gives
\begin{equation*}
 \partial_h^2\K(x,(0,0),1)=2g(x_1)g''(x_2)-2(|D_1|g)(x_1)g'(x_2)=2\Psi(x)\,.
\end{equation*}
Horizontal differentiation of the two zero boundary values gives the other entries.

The horizontal factors and all their derivatives in~$x_1,\ell$ of order at most two are bounded in~$L^1\cap L^\infty$ uniformly for~$\ell\ge0$. Indeed,~$V_\ell'=-P_\ell*|D_1|g$ and~$V_\ell''=-P_\ell*g''$. Both~$|D_1|g$ and~$|D_1|g'$ are integrable and uniformly continuous by the Fourier argument in Lemma~\ref{lem:kernel}. The Poisson convolutions converge at~$\ell=0$ in both norms. The vertical factors under the integral are controlled by~$\int_0^\infty\norm{g'(\cdot+s)}_{L^1\cap L^\infty(0,\infty)}\dd s<\infty$. The endpoint terms are products of Gaussian derivatives and the same horizontal factors. This proves the claimed bounds and continuity at unit time. These functions are continuous and vanish at infinity, so positive-time dilations are also continuous in both norms. Taylor's formula and~\eqref{eq:basebounds} now give~\eqref{eq:kernelquadratic}. Scaling gives~\eqref{eq:kernelhessian}.
\end{proof}

For fixed~$y\in H$, the expansion at the wall implies~$t\K(\cdot,y/\sqrt t,1)\to y_2^2\Psi$ in~$L^1\cap L^\infty$. By~\eqref{eq:kernelquadratic}, for the data in Theorem~\ref{thm:profile},
\begin{equation}\label{eq:linearprofile}
 t^2(S(t)\mu)(\sqrt t\,\cdot)\longrightarrow
 \Psi\int_H y_2^2\dd\mu(y)\quad\text{in }L^1\cap L^\infty\,.
\end{equation}

To control the time integral in~\eqref{eq:cmu}, we first bound the kinetic energy integrated over all positive times.

\begin{lemma}\label{lem:intenergy}
If~$\int_H y_2\dd|\mu|(y)<\infty$, then~$u_\mu\in L^2((0,\infty)\times H)$.
\end{lemma}

\begin{proof}
Write~$u=u_\mu$ and~$v(s)=K_H S(s)\mu$. Apply~\eqref{eq:shift} to~$f=S(s/2)\mu$ at relative time~$s/2$. As~$T\to\infty$,~$v(s+T)\to0$ in~$L^4$. Lower semicontinuity thus gives~$\norm{v(s)}_2^2\le 2\int_s^\infty\norm{S(\sigma)\mu}_2^2\dd\sigma$. Integrating in~$s$, we obtain
\begin{equation}\label{eq:intlinear}
 \int_0^\infty\norm{v(s)}_2^2\dd s
 \le2\int_0^\infty\sigma\norm{S(\sigma)\mu}_2^2\dd\sigma
 \le C\left(\int_H y_2\dd|\mu|(y)\right)^2\,.
\end{equation}
The last inequality follows by Minkowski's inequality,~\eqref{eq:kernelquadratic} and~$\int_0^\infty\min(1,y_2^2/\sigma)^2\dd\sigma=2y_2^2$.

As in the proof of Lemma~\ref{lem:zero}, taking the curl and using~\eqref{eq:integral} gives
\begin{equation}\label{eq:hmu}
 u(t)-v(t)=-\int_0^t S_v(t-s)\PP\dv(u\otimes u)(s)\dd s\,.
\end{equation}
Indeed, the right side has bounded~$L^2$ norm by~\eqref{eq:vdiv} and~$\sup_{s>0}s^{1/4}\norm{u(s)}_4<\infty$. The difference of the two sides vanishes by reflection. In particular,~$u\in L^2(0,b;L^2)$ for every finite~$b$.

For~$r>0$,~$\varphi\in L^2_\sigma$ and~$Q\in C_c^\infty(H)^{2\times2}$, self-adjointness and integration by parts give
\begin{equation*}
 \langle S_v(r)\PP\dv Q,\varphi\rangle
 =-\int_H Q:\nabla S_v(r)\varphi\dd x\,.
\end{equation*}
By~\eqref{eq:vsmooth}, the right side is bounded by~$Cr^{-3/4}\norm Q_{4/3}\norm\varphi_2$. It therefore defines~$S_v(r)\PP\dv Q$ in~$L^2_\sigma$ for~$Q\in L^{4/3}$. For~$Q\in L^2\cap L^{4/3}$, approximate~$Q$ in both norms by the same sequence of smooth compactly supported tensors. The bound just proved and~\eqref{eq:vdiv} with~$q=2$ give the same limit in~$L^2_\sigma$.

Since~$u(s)\in L^2\cap L^4$, we may take~$Q=u(s)\otimes u(s)$ in this identity. With~$a_4(s)=s^{1/4}\norm{u(s)}_4$, estimate~\eqref{eq:vsmooth} with~$q=2,b=4$ gives
\begin{equation*}
 \norm{u(t)-v(t)}_2\le C\int_0^t(t-s)^{-3/4}s^{-1/4}a_4(s)\norm{u(s)}_2\dd s\,.
\end{equation*}
Set~$s=tr$ and take the~$L^2$ norm in~$0<t<b$. The change of variables in this norm contributes~$r^{-1/2}$. Minkowski's inequality gives
\begin{equation*}
 \norm{u-v}_{L^2(0,b;L^2)}
 \le C_*\norm{a_4 u}_{L^2(0,b;L^2)}\,,\quad
 C_*=C\int_0^1(1-r)^{-3/4}r^{-3/4}\dd r<\infty\,.
\end{equation*}
By~\eqref{eq:decay} choose~$R$ with~${C_*\sup_{s\ge R}a_4(s)<1/2}$. For~$b>R$ absorb the part over~$[R,b]$ and use~\eqref{eq:intlinear}. The remaining bound is independent of~$b$, proving the lemma.
\end{proof}

\subsection{The profiles and their common coefficient}

\begin{proof}[Proof of~\eqref{eq:profile}--\eqref{eq:energyprofile} in Theorem~\ref{thm:profile}]
Write~$u=u_\mu$,~$\omega=\omega_\mu$ and~$v(s)=K_H S(s)\mu$. Lemma~\ref{lem:intenergy} gives~$u\in L^2((0,\infty)\times H)$ since~${y_2\le 1+y_2^2}$. By~\eqref{eq:source} the nonlinear term in~\eqref{eq:integral} has integrand~$+\nabla_y\K(x,y,t-s)\cdot(u\omega)(s,y)$. Since~$\dv u=0$,
\begin{align*}
 u_1\omega&=\partial_1(u_1u_2)+\tfrac12\partial_2(u_2^2-u_1^2)\,,\\
 u_2\omega&=\tfrac12\partial_1(u_2^2-u_1^2)-\partial_2(u_1u_2)\,.
\end{align*}
For each~$s>0$, the estimate preceding~\eqref{eq:intlinear} gives~$\norm{v(s)}_2^2\le(2/s)\int_0^\infty\sigma\norm{S(\sigma)\mu}_2^2\dd\sigma<\infty$. By~\eqref{eq:hmu} we have~$u(s)\in L^2$. Applying the Calder\'on--Zygmund estimate to the odd extension of~$\omega(s)$ gives~$\norm{\nabla u(s)}_2\le C\norm{\omega(s)}_2$. Since~$u(s)$ is solenoidal with zero trace, it belongs to~$V$. The products therefore belong to~$W_0^{1,1}$. With~$\K_{ij}=\partial_{y_i}\partial_{y_j}\K$, integration by parts in~$y$ for~$0<s<t/2$ gives the contribution
\begin{equation}\label{eq:stress}
 \int_0^{t/2}\!\int_H
 \big((\K_{22}-\K_{11})u_1u_2+\K_{12}(u_1^2-u_2^2)\big)\dd y\dd s\,.
\end{equation}
For fixed~$s,y$,~$t^2\K_{ij}(\sqrt t\,\cdot,y,t-s)$ converges to~$\K_{ij}(\cdot,0,1)$ by Lemma~\ref{lem:secondkernel}. Its~$L^1\cap L^\infty$ norm is uniformly bounded for~$s<t/2$ by~\eqref{eq:kernelhessian}. Since~$|u|^2$ is integrable in space and time, the rescaled expression in~\eqref{eq:stress} converges in both norms to
\begin{equation*}
 2\Psi\int_0^\infty\!\int_H u_1u_2\dd y\dd s\,.
\end{equation*}

For~$q=1,3$ let~$A_q(t)=t^{2-1/q}\norm{\omega(t)}_q$. The linear and early nonlinear parts are bounded in this norm by~\eqref{eq:kernelquadratic} and~\eqref{eq:kernelhessian}. On the remaining interval use~\eqref{eq:smoothing} with~$r=q$. We obtain
\begin{equation*}
 A_q(t)\le C_{\mu,q}+C_q\sup_{t/2\le s\le t}\sqrt s\,\norm{u(s)}_\infty
                              \sup_{t/2\le s\le t} A_q(s)\,,
\end{equation*}
since~$\int_{t/2}^t(t-s)^{-1/2}s^{-1/2}\dd s$ is constant. By~\eqref{eq:decay} the coefficient of the last supremum is less than~$1/2$ for~$t\ge2R$ with~$R$ large. Taking the supremum on~$[R,b]$ and retaining the finite bound on~$[R,2R]$ gives a bound independent of~$b$. Thus the last interval contributes a quantity tending to zero. For~$q=\infty$ use the bound for~$A_3$ and~\eqref{eq:smoothing} from~$L^3$ to~$L^\infty$. The result follows from
\begin{equation*}
 t^2\int_{t/2}^t(t-s)^{-5/6}s^{-1/2}s^{-5/3}\dd s\le C\,,\quad
 \sqrt s\,\norm{u(s)}_\infty\longrightarrow0\,.
\end{equation*}
Combining these limits with~\eqref{eq:linearprofile} proves~\eqref{eq:profile}.

Fix~$0<a<b$. Since~$u(a)\in V$, we may restart~\eqref{eq:vh}--\eqref{eq:hduh} at~$a$ in~$L^2_\sigma$. The~$L^4$ bound on~$[a,b]$ implies~$u\otimes u\in L^2(a,b;L^2)$. The Stokes form estimate then gives
\begin{equation*}
 u\in C([a,b];L^2_\sigma)\cap L^2(a,b;V)\,,\qquad \partial_t u\in L^2(a,b;V')\,.
\end{equation*}
Testing with~$u$ gives~\eqref{eq:exactenergy} since~$\dv u=0$ and~$u$ has zero trace. The energy is nonincreasing and, by Lemma~\ref{lem:intenergy}, integrable in time. It thus tends to zero. Since~${\norm{\nabla u}_2=\norm{\omega}_2}$, we obtain the first equality by letting the upper limit of integration in~\eqref{eq:exactenergy} tend to infinity. Interpolation in~\eqref{eq:profile} gives the limit of~$s^3\norm{\omega(s)}_2^2$.
\begin{equation*}
 \norm{u(t)}_2^2=2\int_t^\infty\norm{\omega(s)}_2^2\dd s\,,\quad
 s^3\norm{\omega(s)}_2^2\longrightarrow |c_\mu|^2\norm\Psi_2^2\,.
\end{equation*}
For large~$t$,~$(tr)^3\norm{\omega(tr)}_2^2$ is bounded uniformly in~$r\ge1$. Substituting~$s=tr$ and applying dominated convergence, we obtain
\begin{equation*}
 t^2\norm{u(t)}_2^2=2\int_1^\infty r^{-3}(tr)^3\norm{\omega(tr)}_2^2\dd r\longrightarrow |c_\mu|^2\norm{\Psi}_2^2\,.
\end{equation*}
On~$H$, Gaussian integration gives~$\norm{\partial_2^2G_1}_2^2=3/(256\pi)$ and~$\norm{|D_1|\partial_2G_1}_2^2=1/(256\pi)$. The cross term vanishes since~$\int_0^\infty g''g'=0$ for~$g=\ga_1$. Thus~$\norm\Psi_2=1/(8\sqrt\pi)$, which gives~\eqref{eq:energyprofile}.

Set~$\Omega_t=t^2\omega(t,\sqrt t\,\cdot)$ and~$U_t=t^{3/2}(Eu(t))(\sqrt t\,\cdot)$. By homogeneity in~\eqref{eq:velocity},~$U_t=E K_H\Omega_t$. Put~$U=c_\mu E K_H\Psi$. Since~$k$ is integrable on the unit disk and bounded outside it,~\eqref{eq:profile} gives
\begin{equation*}
 \norm{U_t-U}_\infty\le C\big(\norm{\Omega_t-c_\mu\Psi}_1+\norm{\Omega_t-c_\mu\Psi}_\infty\big)\longrightarrow0\,.
\end{equation*}
By~\eqref{eq:energyprofile},~$\norm{U_t}_2=t\norm{u(t)}_2$ stays bounded as~$t\to\infty$. Hence~$U\in L^2(\R^2)$ by Fatou's lemma and~$U_t\rightharpoonup U$ in~$L^2(\R^2)$ by the density of~$C_c^\infty(\R^2)^2$.

To compute~$\norm U_2$, recall that~$u(t)\in H_0^1(H)^2$. Thus~$\dv U_t=0$ and~$\curl U_t=E\Omega_t$ on~$\R^2$. Passing to the limit in distributions gives~$\dv U=0$ and~$\curl U=c_\mu E\Psi$. Put~$F=E(\partial_2G_1|_H)$. Since~$\partial_2G_1$ vanishes on the wall and~$|D_1|$ acts only in~$x_1$,~\eqref{eq:Psi} gives~$E\Psi=(\partial_2-|D_1|)F$. We use the unitary Fourier transform on~$\R^2$ with~$\widehat{\partial_j f}=i\xi_j\widehat f$. For almost every~$\xi$ we have
\begin{equation*}
 |\xi|^2|\widehat U|^2=|\xi\cdot\widehat U|^2+|\xi^\perp\cdot\widehat U|^2=|c_\mu|^2\bigl|i\xi_2-|\xi_1|\bigr|^2|\widehat F|^2=|c_\mu|^2|\xi|^2|\widehat F|^2\,.
\end{equation*}
Cancelling~$|\xi|^2$ for~$\xi\ne0$ and applying Plancherel's theorem, we find
\begin{equation*}
 \norm U_2^2=|c_\mu|^2\norm F_2^2=\frac{|c_\mu|^2}{64\pi^2}\int_H x_2^2 e^{-|x|^2/2}\dd x=\frac{|c_\mu|^2}{64\pi}\,.
\end{equation*}
By~\eqref{eq:energyprofile},~$\norm{U_t}_2\to\norm U_2$. The weak convergence is therefore strong, proving~\eqref{eq:velocityprofile}.
\end{proof}

\begin{proof}[Completion of the proof of Theorem~\ref{thm:profile}]
Let~$\mathcal E=L^2((0,\infty)\times H)^2$ and let~$\mathcal U$ be the space of continuous~$L^4(H)^2$-valued functions on~$(0,\infty)$ with finite norm~$\norm z_{\mathcal U}=\sup_{s>0}s^{1/4}\norm{z(s)}_4$. By Theorem~\ref{thm:second}\textup{(i)} and~\eqref{eq:hls},~$\mu\mapsto u_\mu$ is real analytic from~$\M_2(H)$ into~$\mathcal U$. We prove analyticity into~$\mathcal E$.

Write~$u=u_\mu$,~$v=K_H S(\cdot)\mu$ and put
\begin{equation*}
 (T_z w)(t)=\int_0^t S_v(t-s)\PP\dv(z\otimes w)(s)\dd s\,.
\end{equation*}
By~\eqref{eq:intlinear},~$\mu\mapsto v$ is bounded linear into~$\mathcal E$. Estimate~\eqref{eq:vdiv} gives~$\sup_{t>0}\norm{(T_z w)(t)}_2\le C\norm z_{\mathcal U}\norm w_{\mathcal U}$ by integration of~$(t-s)^{-1/2}s^{-1/2}$. For fixed~$R>0$ let~$\chi$ denote multiplication by~$\ind_{(0,R)}$ in time. By~\eqref{eq:hmu},~$\chi u=\chi v-\chi T_u u$ depends real analytically on~$\mu$ in~$\mathcal E$.

For~$z\in\mathcal U$ and~$w\in\mathcal E$, duality as in the proof of Lemma~\ref{lem:intenergy} gives
\begin{equation*}
 \int_0^t\norm{S_v(t-s)\PP\dv(z\otimes w)(s)}_2\dd s
 \le C\int_0^t(t-s)^{-3/4}\norm{z(s)}_4\norm{w(s)}_2\dd s\,.
\end{equation*}
The substitution~$s=tr$ and Minkowski's inequality show that the right side belongs to~$L^2(0,\infty)$. Thus the integral defining~$(T_z w)(t)$ converges absolutely in~$L^2_\sigma$ for almost every~$t$, and
\begin{equation*}
 \norm{T_z w}_{\mathcal E}
 \le C_*\left(\int_0^\infty s^{1/2}\norm{z(s)}_4^2\norm{w(s)}_2^2\dd s\right)^{1/2}\,.
\end{equation*}
If~$w\in\mathcal U\cap\mathcal E$, then~$(z\otimes w)(s)\in L^2\cap L^{4/3}$ for almost every~$s$. By the duality identity in the proof of Lemma~\ref{lem:intenergy}, the two integrands agree for such~$s$ and every~$t>s$. Hence both definitions of~$T_z w$ agree almost everywhere. Since Lemma~\ref{lem:intenergy} gives~$u\in\mathcal E$, we can now read~\eqref{eq:hmu} as~$u=v-T_u u$ in~$\mathcal E$.

The map~$z\mapsto T_z$ is linear and~$\norm{T_z w}_{\mathcal E}\le C_*\norm z_{\mathcal U}\norm w_{\mathcal E}$. At any fixed datum, choose~$R$ by~\eqref{eq:decay} so that~$C_*\sup_{s\ge R}s^{1/4}\norm{u(s)}_4<1/2$. This inequality persists in a neighbourhood by continuity in~$\mathcal U$. In that neighbourhood the equation
\begin{equation*}
 \big(I+T_u(I-\chi)\big)u=v-T_u(\chi u)
\end{equation*}
has an analytic right side in~$\mathcal E$ and the operator on the left has an analytic inverse by the Neumann series. This proves the assertion for~$u$ and hence for~$c_\mu$ by~\eqref{eq:cmu}.

Set~$c(\alpha)=c_{\alpha\delta_{(0,1)}}$ and denote the corresponding velocity by~$u^\alpha$. Horizontal translation and parabolic scaling give the velocity of a vortex at~$(a,h)$ as~$h^{-1}u^\alpha(t/h^2,(x_1-a)/h,x_2/h)$. Both terms in~\eqref{eq:cmu} therefore scale by~$h^2$. For the reflection~$P(x_1,x_2)=(-x_1,x_2)$, the velocity~$Pu^\alpha(t,Px)$ has vorticity~$-\omega_{\alpha\delta_{(0,1)}}(t,Px)$. The transformed fields satisfy~\eqref{eq:mild} by the symmetries of the kernel. Uniqueness gives~$u^{-\alpha}(t,x)=Pu^\alpha(t,Px)$ and hence~$c(-\alpha)=-c(\alpha)$. Since~$u^0=0$, the quadratic term in~\eqref{eq:cmu} has derivative zero at~$\alpha=0$. Thus~$c'(0)=1$. The zeros of this real analytic function are isolated.
\end{proof}

Dalibard and Gallay~\cite{DG} obtained an upper bound of order~$t^{-1/2}$ for the sum of the vorticity~$L^1$ norm and the velocity~$L^2$ norm of a single vortex. Estimating the dipole and the wall term separately gives this order for the linear evolution. Their first derivatives in the source height agree at the wall, as seen in~\eqref{eq:firstcancel}. For the unit vortex,~\eqref{eq:linearprofile} gives~$t\norm{S(t)\delta_{(0,1)}}_1\to\norm{\Psi}_1>0$. Both norms of the nonlinear solution have order~$t^{-1}$ when~$c_\mu\ne0$. We have not determined whether~$c(\alpha)$ can vanish for~$\alpha\ne0$.

\appendix
\section{Distributional initial vorticity}\label{sec:dist}

\begin{proof}[Proof of Theorem~\ref{thm:dist}]
Let~$b(t)=ES(t)\dv F_0$ and~$a=a_\mu+b$. By~\eqref{eq:combine} and~\eqref{eq:distinput},~$b$ satisfies the assumptions of Lemma~\ref{lem:blow}. The interior trace of~$Ja$ in distributions is~$\mu+\dv F_0$. Indeed, for~$\varphi\in C_c^\infty(H)$ with support at distance~$d>0$ from the wall,~\eqref{eq:kernelpoint} gives
\begin{equation*}
 \sup_{y\in H}\left|\int_H\varphi(x)\nabla_y\K_2(x,y,t)\dd x\right|
 \le C\norm\varphi_1t^{-3/2}e^{-d^2/(5t)}\,.
\end{equation*}
The free part gives~$-\int_H F_0\cdot\nabla\varphi$ in the limit by uniform convergence of~$\nabla G_t*E\varphi$.

On~$X_T^0$ the norm of~$\D_H L_b$ tends to zero with~$T$. Hence~$I+\D_H L_a$ has a bounded inverse for small~$T$ by Proposition~\ref{prop:multi}. The term~$\D_H B(a_\mu,a_\mu)$ belongs to~$X_T^0$ and tends to zero in~$L^1$ by Lemma~\ref{lem:forcing}. The other terms of~$B(a,a)$ contain~$b$ and belong to~$Y_T^0$. Thus the contraction in~\eqref{eq:fixed}, with~$a$ in place of~$a_\mu$, gives a solution~$W=a+w$ of~\eqref{eq:augmented} with~$w\in X_T^0$ and~$\norm{w(t)}_1\to0$. The range of the operators and~\eqref{eq:combine} give the mild solution as in Lemma~\ref{lem:integral}. Lemma~\ref{lem:restart} continues it globally.

It remains to recover~\eqref{eq:augmented} from a distributional trace. Let~$\omega$ be any solution in the stated class. Put~$e=\omega-Ja$ and~$F=u\omega$. Then~$\norm{e(s)}_p\le Cs^{-1/4}$ and~$\norm{F(s)}_1\le Cs^{-1/2}$ near zero. The kernel formula gives the heat equation for~$Ja$ in the interior. Integrating~$\partial_s e=\Delta e-\dv F$ from zero against~$\chi\in C_c^\infty(H)$ gives
\begin{equation}\label{eq:pairing}
 |\langle e(s),\chi\rangle|\le
 C\big(s^{3/4}\norm{\Delta\chi}_4+\sqrt s\,\norm{\nabla\chi}_\infty\big)\,.
\end{equation}
The same estimate holds if the trace is prescribed along a sequence, by starting the integration at those times.

Fix~$x\in H$,~$t>0$ and put~$\psi_s(y)=\K(x,y,t-s)$ for~$0<s<t/2$. By~\eqref{eq:kernelpoint} and the zero boundary values in the source variable, the zero extensions of~$\psi_s$ are uniformly bounded in~$W^{1,4}\cap W^{1,\infty}$. For~$0<\varepsilon<1$ choose~$\chi\in C_c^\infty(H)$ with
\begin{equation*}
 \norm{\psi_s-\chi}_4\le C\varepsilon\,,\quad
 \norm{\Delta\chi}_4\le C/\varepsilon\,,\quad
 \norm{\nabla\chi}_\infty\le C\,.
\end{equation*}
To obtain~$\chi$, translate the zero extension upwards by~$2\varepsilon$ and convolve with a smooth mollifier of radius~$\varepsilon$. The first derivatives bound the translation and convolution errors. One derivative on the mollifier gives the second derivative estimate. A smooth cutoff on a sufficiently large ball of radius at least one makes the remaining~$L^4$ error at most~$\varepsilon$ and preserves the bounds. Taking~$\varepsilon=\sqrt s$ in~\eqref{eq:pairing}, we find
\begin{equation*}
 |S(t-s)e(s)(x)|\le C_{x,t}\big(s^{-1/4}\varepsilon+s^{3/4}/\varepsilon+\sqrt s\big)
 \longrightarrow0\,.
\end{equation*}
By the positive-time equation,
\begin{equation*}
 S(t-s)e(s)=e(t)+\int_s^t S(t-r)\dv F(r)\dd r\,.
\end{equation*}
The right side has a strong limit in~$L^1$ by~\eqref{eq:beta}. The pointwise limit just proved identifies it as zero. This proves~\eqref{eq:augmented}.

By Lemma~\ref{lem:blow},~$E\omega-a\in X_T^0$. Applying the inverse of~$I+\D_H L_a$ to the difference of the two remainder equations gives equality for small time as in the proof of Theorem~\ref{thm:main}\textup{(i)}. Positive-time uniqueness extends the equality. Interpolating the~$L^1$ convergence of the constructed remainder with~\eqref{eq:blowconclusion} proves~\eqref{eq:distlimit}.
\end{proof}

\begin{example}\label{ex:infinite}
Choose~$\Phi\in C_c^\infty(B(0,1))^2$ with~$\dv\Phi\not\equiv0$. Let~$z_j=(3j,1)$,~$\delta_j=2^{-j-1}$ and
\begin{equation*}
 F_j(x)=\frac1{j\delta_j}\Phi\left(\frac{x-z_j}{\delta_j}\right)\,,\quad
 F_0=\sum_{j\ge1}F_j\,,\quad f_j=\dv F_j\,.
\end{equation*}
The supports are disjoint and
\begin{equation*}
 \sum_j\norm{F_j}_1=\norm\Phi_1\sum_j\delta_j/j<\infty\,,\quad
 \sum_j\norm{f_j}_1=\norm{\dv\Phi}_1\sum_j1/j=\infty\,.
\end{equation*} The density~$\dv F_0$ is smooth. Interpolating~\eqref{eq:linearlift} with the~$L^1$ estimate in~\eqref{eq:basebounds} and using~${\norm{f_j}_p=C/(j\sqrt{\delta_j})}$ gives the first of the two bounds
\begin{equation*}
 t^{1/4}\norm{S(t)f_j}_p\le\frac Cj
 \min\left\{\left(\frac{\sqrt t}{\delta_j}\right)^{1/8},\frac{\delta_j}{\sqrt t}\right\}\,.
\end{equation*}
The second follows by applying~\eqref{eq:basebounds} to the divergence of~$F_j$. Choose~$N$ with~$\delta_{N+1}<\sqrt t\le\delta_N$. The sum is bounded by a constant times
\begin{equation*}
 \sum_{j\le N}2^{-(N-j)/8}/j+\sum_{j>N}2^{-(j-N)}/j\longrightarrow0\,.
\end{equation*}
Thus~\eqref{eq:distinput} holds. We may add any finite measure to this initial density. The resulting solution has unbounded~$L^1$ norm near zero, since a bounded sequence of vorticities would have a finite measure as a subsequential trace.
\end{example}

\section*{Statements and Declarations}
\begingroup
\small
\noindent\textbf{Competing interests.} The authors declare no competing interests.

\smallskip
\noindent\textbf{Data availability.} No datasets were generated or analysed in this theoretical study.

\smallskip
\noindent\textbf{Use of artificial intelligence.} OpenAI Codex was used to search the literature, develop and check the mathematical arguments, draft and revise the English text, and prepare the \LaTeX{} source. The authors are responsible for the content of the manuscript.
\par
\endgroup

\end{document}